%% file: main.tex
\documentclass[a4paper,twoside,11pt,notitlepage]{report}

\usepackage[a4paper,hmargin={2.54cm,2.54cm},vmargin={3.175cm,3.175cm}]{geometry}
\usepackage{amsmath,amssymb,amsthm,mathtools,bm,mathrsfs}
\usepackage[dvipsnames,svgnames,x11names]{xcolor}
\usepackage[colorlinks=true,linkcolor=Maroon,citecolor=Maroon,urlcolor=Maroon]{hyperref}
\usepackage{caption,array,enumerate,tabularx,ragged2e}
\usepackage{graphicx,float,subcaption,placeins}
\usepackage{tikz,longtable,booktabs,threeparttable,multirow}
\usepackage[ruled,linesnumbered]{algorithm2e}
\usepackage{listings,titlesec,enumitem}
\usepackage[numbers]{natbib}
\setcitestyle{numbers}

\theoremstyle{plain}
\newtheorem{thm}{Theorem}[section]
\newtheorem{lemma}[thm]{Lemma}

\newtheorem{coro}[thm]{Corollary}
\newtheorem{prop}[thm]{Proposition}

\theoremstyle{definition}

\newtheorem{asm}[thm]{Assumption}

\theoremstyle{remark}
\newtheorem{rem}{Remark}[section]

\newcommand{\dd}{\,\mathrm{d}}
\newcommand{\R}{\mathbb{R}}
\newcommand{\KL}{\mathrm{KL}}
\newcommand{\E}{\mathbb{E}}
\providecommand{\I}{\mathrm{I}}
\newcommand{\diver}{\nabla\!\cdot}

\title{Noise Control in Conditional Diffusion Models:\\
Theoretical Optimal Structure, Smoothed Schedules, and Experimental Validation}
\author{%
  Junle He\textsuperscript{1}\qquad
  Weiqi Tao\textsuperscript{1}\qquad
  Fu Zhang\textsuperscript{2,}\thanks{Corresponding author. Email: \href{mailto:fuzhang82@gmail.com}{\texttt{fuzhang82@gmail.com}}.
  Fu Zhang's research is supported by the National Natural Science Foundation of China (No.~42450269).}\\[0.55em]
  \normalsize\textsuperscript{1}\,Fudan University\\
  \normalsize\textsuperscript{2}\,University of Shanghai for Science and Technology%
}
\hypersetup{
  pdftitle={Noise Control in Conditional Diffusion Models: Theoretical Optimal Structure, Smoothed Schedules, and Experimental Validation},
  pdfauthor={Junle He, Weiqi Tao, Fu Zhang}
}
\date{}

\renewcommand{\thesection}{\arabic{section}}
\renewcommand{\thesubsection}{\thesection.\arabic{subsection}}
\renewcommand{\thesubsubsection}{\thesubsection.\arabic{subsubsection}}
\titleformat{\section}{\normalfont\Large\bfseries}{\thesection}{1em}{}
\titlespacing*{\section}{0pt}{3.5ex plus 1ex minus .2ex}{2.3ex plus .2ex}
\newcommand{\mainsection}[1]{\section{#1}}
\begin{document}
\maketitle

\section*{Abstract}

This paper studies how the error induced by approximate conditional guidance propagates under noise scheduling in conditional diffusion models. Assuming an exact unconditional score, we upper-bound the relative-entropy error by a terminal-value ordinary differential equation (ODE) whose solution can be optimized. Pontryagin's maximum principle (PMP) then shows that, under a total noise budget and an amplitude constraint, normal minimizers of the simplified problem are bang-bang wherever the switching function is nonzero; a bang-bang conclusion almost everywhere requires its zero set to have measure zero. We further organize six likelihood-proxy families motivated by common guidance methods, compute the evaluation coefficients and switching functions explicitly in linear-Gaussian models, and smooth the hard bang-bang rule into continuous schedules that can be implemented in practice. Numerical experiments show that fixed pulse rules generally outperform cosine and related baselines in Kullback--Leibler (KL)-type surrogate metrics. An eight-mode toy experiment and small-scale CIFAR-10 experiments are used to examine mode coverage and image-generation performance.

\noindent\textbf{Keywords:} conditional diffusion models; noise scheduling; relative entropy; bang-bang control; data assimilation

\mainsection{Introduction}

Diffusion models have become fundamental tools for generative modeling, inverse problems, and conditional sampling. In the continuous-time formulation, a score-based generative model gradually transforms data into a readily sampled noise distribution through a forward diffusion process, and then generates samples from noise through a reverse stochastic differential equation (SDE) or its corresponding probability-flow ODE \cite{song2021score}. This framework decomposes sampling error into analyzable sources: the choice of the forward process, score-estimation error, reverse-time discretization error, initialization error, and numerical integration error. Recent theoretical work has established convergence guarantees from the perspectives of KL divergence, Wasserstein distance, Fisher information, stochastic control, and partial differential equations. For example, Conforti--Durmus--Gentiloni Silveri prove KL convergence bounds under finite Fisher-information assumptions for Ornstein--Uhlenbeck and kinetic Ornstein--Uhlenbeck (OU/kOU) score diffusion models \cite{conforti2025kl}; Hagemann et al. study well-posedness and multilevel discretization for infinite-dimensional score-based diffusion \cite{hagemann2025multilevel}; and Zhang et al. reveal control and Hamilton--Jacobi--Bellman (HJB) structure through Wasserstein proximal operators and mean-field games \cite{zhang2024wpo}. Together, these works show that sampling quality depends not only on network architecture, but also on the forward noise process, reverse dynamics, and the way information is propagated.

This paper considers the conditional counterpart of this question. In image generation, medical imaging, data assimilation, posterior sampling, and controllable generation, a sampler must generate samples consistent with class labels, observations, text prompts, physical constraints, or an external differentiable energy. Let $X_t$ denote the forward diffusion state. The exact conditional reverse drift involves the likelihood
\[
  \ell_t(x)=p(y\mid X_t=x)
\]
or its gradient $\nabla\log\ell_t(x)$. In practical algorithms, however, $\ell_t$ is often unavailable. Classifier guidance uses a classifier gradient to guide reverse sampling \cite{dhariwal2021beat}; classifier-free guidance (CFG) replaces an explicit likelihood with a linear combination of conditional and unconditional scores \cite{ho2022cfg}; diffusion posterior sampling (DPS) expresses an observation residual as an approximate likelihood gradient \cite{chung2022dps}; and Universal Guidance (UG) and FreeDoM add external differentiable constraints directly to the score \cite{bansal2023ug,yu2023freedom}. Although effective in applications, these methods can introduce bias by replacing the true likelihood score with a proxy score.

Existing research on conditional diffusion addresses this bias along two main lines. One line designs conditional guidance itself, including classifiers, conditional networks, approximate observation likelihoods, external energies, and posterior constraints; its focus is typically to make the guidance more accurate or stable. The other line studies how guidance strength should vary with time, for example by adjusting CFG weights, restricting the guidance window, or disabling guidance at high- or low-noise stages \cite{karras2024cfgsched,karras2024interval}. These studies show that applying the same conditional model with different strengths at different noise levels can markedly change sample quality. Noise scheduling itself has also attracted attention in unconditional diffusion theory: the forward diffusion intensity determines how information is destroyed and reconstructed, and analyses based on error bounds and optimal control indicate that, under simplified criteria, an optimal schedule may have bang-bang structure \cite{strasman2025noise}. Existing discussions, however, generally treat ``how to set guidance strength'' and ``how to set the noise schedule'' separately. A unified, directly optimizable formulation for the propagation of conditional-proxy error under a fixed noise budget remains lacking.

The central question of this paper is therefore: with a fixed total noise budget and a bound on instantaneous noise intensity, how should one choose the noise schedule $\beta(t)$ to reduce the propagation of approximation error introduced by conditional guidance? More specifically, write the practical conditional proxy as $\tilde\ell_t$ and define the substitution ratio as
\[
  m_t(x)=\frac{\tilde\ell_t(x)}{\ell_t(x)}.
\]
If the unconditional score has been learned accurately, the essential difference between the exact and proxy conditional reverse processes is $\nabla\log m_t$. Accordingly, we isolate the propagation of conditional-proxy error in the reverse dynamics rather than attempting to analyze training error, unconditional-score error, and sampling discretization simultaneously. Let $q_t$ and $\tilde q_t$ be the densities of the exact and proxy conditional reverse processes, respectively. We use the terminal relative entropy
\[
  k_0=\KL(\tilde q_0\|q_0)
\]
as a theoretical measure of conditional bias and study its upper bound under different $\beta(t)$.

The problem has three principal difficulties. First, the true $\ell_t(x)=p(y\mid X_t=x)$ is rarely available in closed form for general nonlinear, high-dimensional, non-Gaussian data distributions. Even when $\ell_0$ or the observation model is known, propagating it through the forward diffusion usually requires solving a high-dimensional Fokker--Planck or conditional-density problem. Second, common guidance proxies are heterogeneous: frozen initial-time likelihoods, time-varying powered likelihoods, scaled conditional likelihoods, classifier guidance, CFG score mixing, and training-free gradient guidance yield different forms of $\nabla\log\tilde\ell_t$. Third, $\beta(t)$ is not merely a weight in the objective: it changes the forward marginal $p_t$, the true likelihood $\ell_t$, the reverse-path distribution $\tilde q_t$, and the relative-entropy dissipation term. Directly solving the full closed-loop problem is therefore difficult and offers little interpretability.

We develop the analysis in three steps. First, we assume exact matching of the unconditional score and restrict the error source to $\nabla\log m_t$. Starting from the exact and proxy conditional Fokker--Planck equations, we derive a relative-entropy evolution identity. Second, using a log-Sobolev inequality (LSI) and Young's inequality, we control the true error $k_t$ by a simpler terminal-value ODE upper-bound system. Here $\overline{k}_t$ denotes the upper bound delivered by the closed ODE evaluation system, and $\overline{k}_0$ becomes the surrogate objective optimized and compared below. This avoids the closed-loop complexity of full density evolution while retaining explicit upper-bound control of $k_t$. Third, we treat $\beta(t)$ as the control and minimize $\overline{k}_0$ subject to
\[
  \int_0^T \beta(t)\dd t=C,\qquad 0\leq\beta(t)\leq\beta_{\max}.
\]
Because the evaluation system is affine in the control, PMP yields a bang-bang structure: except in degenerate cases, the optimal schedule takes only the endpoint values $0$ and $\beta_{\max}$. This is a structural result, rather than a closed-form solution for every practical data distribution.

To turn the structural conclusion into a computable object, we further study linear-Gaussian models. Under linear-Gaussian observations and variance-preserving (VP) forward diffusion, the forward marginal, true conditional likelihood, exact conditional reverse density, and proxy reverse density all admit finite-dimensional moment equations. This makes $A_t$, $J_t$, and the switching function explicit or numerically computable, and allows us to test whether the conclusion of Section 2 manifests as pulse-like noise. The one-dimensional case shows that bang-bang structure alone does not guarantee a unique switching location. In higher dimensions, the optimal pulse placement depends on the proxy family and the guidance-strength profile, and generally cannot be inferred from a local sign test. We therefore use the Gaussian calculations to motivate simplified practical rules: for the first four proxy families, a smoothed double-window schedule as a default candidate; for CFG and training-free gradient guidance, a smoothed monotone-increasing or single-window schedule by default.

The contributions are as follows. First, we formulate likelihood-proxy error in conditional diffusion as a unified relative-entropy propagation problem and distinguish it from unconditional-score error. Second, we derive a closed ODE evaluation upper bound from the relative-entropy identity and prove bang-bang optimal structure for the simplified problem under budget and amplitude constraints. Third, in the linear-Gaussian setting, we compute the true conditional likelihood, proxy error source, and finite-dimensional switching function explicitly, and verify pulse-like solutions numerically using the switch point algorithm (SPA) and the method of successive approximations (MSA). Fourth, we give a unified description and fixed bang-bang scheduling recommendations for six common conditional-guidance proxies, and compare them with cosine baselines in VP surrogate examples and CIFAR-10 class-conditional CFG experiments. The theoretical objective is the KL-type upper bound $\overline{k}_0$; the CIFAR-10 experiment separately assesses empirical residual load and Fr\'echet inception distance (FID). The conclusions should therefore be interpreted as an analysis of conditional-proxy error propagation and noise-schedule structure, not as a global guarantee for every generative-quality metric.

The remainder is organized as follows. Section 2 establishes the ODE evaluation system for likelihood-substitution error in conditional diffusion and proves bang-bang structure for the simplified optimal-control problem. Section 3 studies linear-Gaussian models, using closed-form likelihoods and closed moment equations to obtain computable evaluation coefficients and switching functions, then solves optimal schedules in higher-dimensional examples with SPA/MSA; technical intermediate derivations are deferred to the appendix. Section 4 explains why the explicit Gaussian results do not directly cover general data distributions, presents scheduling rules and numerical verification for six common guidance proxies, and gives smoothed engineering schedules together with separate eight-mode toy-data and CIFAR-10 image experiments. Section 5 summarizes the main conclusions and directions for future improvement.

\mainsection{ODE Evaluation of Likelihood-Substitution Error and Bang-Bang Noise Scheduling in Conditional Diffusion}

This section develops the theoretical framework of this paper. We first express proxy-likelihood substitution in the conditional reverse diffusion process as a unified error term, then upper-bound relative-entropy error by a computable ODE evaluation system, and finally formulate noise-schedule selection as an optimal-control problem with a budget constraint and prove its bang-bang structure.

\subsection{Conditional Reverse Diffusion and the Noise-Scheduling Optimization Problem}

We fix notation and write the exact and proxy conditional reverse processes. The only source of error is the substitution of $\tilde\ell_t$ for $\ell_t$; on this basis, we formulate the noise-scheduling problem for the terminal relative entropy $k_0=\KL(\tilde q_0\|q_0)$ in \eqref{eq:true-control-problem}.

Consider the continuous-time forward diffusion
\begin{equation}
  \dd X_t=f(t,X_t)\dd t+\sqrt{\beta(t)}\dd W_t,
  \qquad X_0\sim p_0,
  \label{eq:forward-sde}
\end{equation}
where $\beta(t)\geq0$ is the noise schedule and $X_t\in\R^d$. The forward density $p_t$ satisfies the Fokker--Planck equation $\partial_t p_t=-\diver(f_t p_t)+\frac12\beta(t)\Delta p_t$.

For an observation $y\in\R^m$, the conditional density of the forward state is
\[
  p_t(x\mid y)\propto p_t(x)p(y\mid X_t=x).
\]
Therefore, the drift of the exact reverse SDE corresponding to the conditional state process $X_t\mid y$ is determined by the conditional score
\[
  \nabla\log p_t(x\mid y)=\nabla\log p_t(x)+\nabla\log\ell_t(x),
\]
The exact conditional reverse process is
\begin{equation}
  \dd \overleftarrow X_t=
  \Bigl[f_t-\beta(t)(\nabla\log p_t+\nabla\log\ell_t)\Bigr](\overleftarrow X_t)\dd t
  +\sqrt{\beta(t)}\dd\overleftarrow W_t.
  \label{eq:exact-reverse-sde}
\end{equation}
In practice, $\ell_t$ is often replaced by a proxy likelihood $\tilde\ell_t$. With $m_t(x)=\tilde\ell_t(x)/\ell_t(x)$, the proxy reverse process is
\begin{equation}
  \dd \widetilde{\overleftarrow X}_t=
  \Bigl[f_t-\beta(t)(\nabla\log p_t+\nabla\log\ell_t+\nabla\log m_t)\Bigr](\widetilde{\overleftarrow X}_t)\dd t
  +\sqrt{\beta(t)}\dd\overleftarrow W_t.
  \label{eq:proxy-reverse-sde}
\end{equation}
Let $\tilde q_t$ denote its density. The unconditional score is assumed exact, so the two reverse processes differ only through $\nabla\log m_t$. Their Fokker--Planck equations are, respectively,
\begin{align}
  \partial_t q_t&=-\diver\Bigl[\bigl[f_t-\beta(t)(\nabla\log p_t+\nabla\log\ell_t)\bigr]q_t\Bigr]-\frac12\beta(t)\Delta q_t,\label{eq:fp-q}\\
  \partial_t\tilde q_t&=-\diver\Bigl[\bigl[f_t-\beta(t)(\nabla\log p_t+\nabla\log\ell_t+\nabla\log m_t)\bigr]\tilde q_t\Bigr]-\frac12\beta(t)\Delta\tilde q_t.\label{eq:fp-q-tilde}
\end{align}
Here time runs from $T$ to $0$ in the reverse SDEs; the negative diffusion term in the displayed density equations uses the original forward-time coordinate.  The derivation is given in Appendix~\ref{app:kl-evolution}.  We take $q_T=\tilde q_T=\mathcal N(0,I_d)$ to isolate proxy error under a common initialization.  In this convention, $q_t$ denotes the reference process with the exact conditional score, and need not equal $p_t(\cdot\mid y)$: that equality requires initialization from $p_T(\cdot\mid y)$.  Consequently, $k_0$ measures discrepancy from the reference reverse process; it excludes initialization bias relative to the true posterior.

The scheduling objective is to minimize the final relative-entropy error:
\begin{equation}
  \min_{\beta(\cdot)} k_0,\qquad k_0:=\KL(\tilde q_0\|q_0),\qquad\text{s.t.}\qquad
  \int_0^T\beta(t)\dd t=C,\quad0\leq\beta(t)\leq\beta_{\max}.
  \label{eq:true-control-problem}
\end{equation}
Below, the computable ODE upper bound $\overline{k}_0$ replaces the intractable $k_0$.

\subsection{The Simplified Optimal-Control Problem and the ODE Evaluation System}

We convert the true relative-entropy error into an optimizable ODE evaluation objective. The aim is not to solve the full closed-loop optimal-control problem for the reverse SDE directly, but to obtain a simplified system that captures accumulated proxy error while making the structure of noise scheduling analyzable.

Let $k_t:=\KL(\tilde q_t\|q_t)$, $r_t:=\tilde q_t/q_t$, and $m_t:=\tilde\ell_t/\ell_t$. The \textbf{simplified surrogate objective used for optimization} is the terminal ODE upper bound
\begin{equation}
  \overline{k}_0:=\int_0^T C_\varepsilon\beta(s)J_s\exp\!\Bigl(-\int_0^sA_r\beta(r)\dd r\Bigr)\dd s,
  \label{eq:k0-formula}
\end{equation}
where $0<\varepsilon<1/2$ is fixed and
\begin{equation}
  J_t:=\int\tilde q_t|\nabla\log m_t|^2\dd x,\qquad
  A_t:=\Bigl(\frac12-\varepsilon\Bigr)\alpha_t,\qquad C_\varepsilon:=\frac1{4\varepsilon}.
  \label{eq:A-J-C}
\end{equation}
Here $\alpha_t$ is the LSI constant of $q_t$:
\begin{equation}
  \KL(\nu\|q_t)\leq\frac1{\alpha_t}\I(\nu\|q_t),\qquad
  \I(\nu\|q_t):=\int\nu|\nabla\log(\nu/q_t)|^2\dd x.
  \label{eq:lsi}
\end{equation}
A bounded data distribution convolved with a sufficiently strong Gaussian kernel may satisfy \eqref{eq:lsi} (Appendix~\ref{app:lsi-sufficient}); the linear-Gaussian section uses an explicit Gaussian $\alpha_t$.

Subtracting the exact and proxy conditional Fokker--Planck equations and integrating by parts gives the relative-entropy evolution identity in Appendix~\ref{app:kl-evolution}:
\begin{equation*}
  \frac{\dd}{\dd t}k_t=\frac12\beta(t)\int\tilde q_t|\nabla\log r_t|^2\dd x-
  \beta(t)\int\tilde q_t\langle\nabla\log r_t,\nabla\log m_t\rangle\dd x.
\end{equation*}
Under \eqref{eq:lsi}, Young's inequality applied to the cross term yields the closed inequality (see Appendix~\ref{app:kl-closure})
\begin{equation}
  \frac{\dd}{\dd t}k_t\geq A_t\beta(t)k_t-C_\varepsilon\beta(t)J_t.
  \label{eq:closed-kl-ineq}
\end{equation}
The corresponding terminal-value ODE is
\begin{equation}
  \overline{k}_t'=A_t\beta(t)\overline{k}_t-C_\varepsilon\beta(t)J_t,\qquad\overline{k}_T=0,
  \label{eq:k-ode}
\end{equation}
and, together with $k_T=0$, the comparison principle gives
\begin{equation}k_t\leq\overline{k}_t,\qquad t\in[0,T].\label{eq:comparison}\end{equation}
The proof is in Appendix~\ref{app:comparison}. The explicit solution is
\begin{equation}
  \overline{k}_t=e^{\Lambda(t)}\int_t^TC_\varepsilon\beta(s)J_se^{-\Lambda(s)}\dd s,
  \qquad\Lambda(t)=\int_0^tA_r\beta(r)\dd r.
  \label{eq:k-general}
\end{equation}
Hence $k_0\leq\overline{k}_0$, and we solve
\begin{equation}
  \min_{\beta(\cdot)}\overline{k}_0\qquad\text{s.t.}\qquad
  \int_0^T\beta(t)\dd t=C,\quad0\leq\beta(t)\leq\beta_{\max}.
  \label{eq:control-problem}
\end{equation}
Assume $0<C<\beta_{\max}T$ for the nontrivial scheduling problem; the endpoint budgets give constant controls.  The entropy calculations require positive, sufficiently smooth densities, finite relative entropy and Fisher information, and decay sufficient for all integrations by parts.  In general, $J_t$ depends on $\tilde q_t$; this section first analyzes the \textbf{simplified} open-loop problem in which $A_t$ and $J_t$ are frozen known functions of time.

\subsection{PMP and the Bang-Bang Optimal Schedule}

We apply PMP to the simplified ODE evaluation system. The key point is that for a normal optimal control, an affine Hamiltonian selects the endpoints $0$ and $\beta_{\max}$ wherever its switching function is nonzero.  Bang-bang behavior almost everywhere additionally requires a zero set of measure zero.

Define
\begin{equation}w_t:=\exp\!\Bigl(-\int_0^tA_s\beta(s)\dd s\Bigr),\qquad w_0=1,\label{eq:def-w}\end{equation}
so that $\dot w_t=-A_t\beta(t)w_t$. Then minimizing $\overline{k}_0$ is equivalent (Appendix~\ref{app:y-ode}) to
\begin{equation}
  \min_{\beta(\cdot)}\mathcal J[\beta]:=C_\varepsilon\int_0^TJ_t\beta(t)w_t\dd t,
  \qquad\dot w_t=-A_t\beta(t)w_t,\quad w_0=1.
  \label{eq:forward-control-problem}
\end{equation}
With budget multiplier $\lambda$, the Hamiltonian is
\begin{equation}
  \mathcal H(t,w,u,p,\lambda)=u\Bigl[\bigl(C_\varepsilon J_t-A_tp\bigr)w+\lambda\Bigr].
  \label{eq:hamiltonian-ode}
\end{equation}

\begin{thm}[General bang-bang criterion under PMP]
\label{thm:pmp-ode}
Let $\beta^\ast(\cdot)$ be a normal optimal schedule for \eqref{eq:control-problem}, with corresponding state $w^\ast$. Then there are $p_t,\lambda$ such that $\dot p_t=-\beta^\ast(t)(C_\varepsilon J_t-A_tp_t)$, $p_T=0$, and the switching function $\Phi_t=(C_\varepsilon J_t-A_tp_t)w_t^\ast+\lambda$ gives
\[
\beta^\ast(t)=\begin{cases}0,&\Phi_t>0,\\\beta_{\max},&\Phi_t<0,\end{cases}\qquad\text{a.e.}
\]
If the zero set $\{t:\Phi_t=0\}$ has Lebesgue measure zero, the optimal schedule is bang-bang almost everywhere.  PMP alone does not determine the control on a zero set of positive measure.
\end{thm}

\begin{rem}[A checkable form of the switching-function sign]
Since $w_t^\ast>0$ by \eqref{eq:def-w},
\[
\Phi_t>0\quad\Longleftrightarrow\quad C_\varepsilon J_t+\frac{\lambda}{w_t^\ast}>A_tp_t.
\]
This gives a direct criterion. The left-hand side is determined jointly by the error-source strength $J_t$ and the budget-multiplier term, whereas the right-hand side is determined by the LSI dissipation coefficient $A_t$ and the adjoint $p_t$. Thus, where $J_t$ or the budget term is relatively large, increasing $u=\beta(t)$ has a positive marginal contribution to the Hamiltonian and the optimizer tends to choose $u=0$; when the inequality is reversed, it chooses $u=\beta_{\max}$.
\end{rem}
The proof is in Appendix~\ref{app:pmp-bangbang}. Since $J_t$ in practical guidance often contains nonmonotone factors such as $s(t)^2$, the actual waveform must be determined from $\Phi_t$ or numerical optimization (Section~4).

\mainsection{Closed-Form Solutions, Switching Functions, and Numerical Computation in the Linear-Gaussian Setting}
\label{ch:gaussian}\label{sec:ch6-assumptions}

This section develops the linear-Gaussian model, where the likelihood score, error-source strength, and LSI coefficient can be computed from finite-dimensional equations.  Section~\ref{sec:ch6-tf-tilde} introduces the forward process and guidance proxy; Section~\ref{sec:ch6-closed-system} derives the evaluation system and switching function; and Section~\ref{sec:ch6-spa} presents SPA/MSA computations.  Supporting derivations appear in Appendices~\ref{app:scalar-gaussian} and~\ref{app:gaussian-calculations}.

\begin{asm}[Exact matching of the unconditional marginal]
\label{asp:exact-uncond}
For every feasible $\beta(\cdot)$, the marginal $p_t$ of the forward SDE~\eqref{eq:forward-sde} exactly equals the $\mathcal N(\chi_t m_0,C_t)$ distribution in Proposition~\ref{prop:forward-gaussian}; the error-source strength $J_t$ is due solely to $\nabla\log m_t$, rather than to a mismatch in $\nabla\log p_t$.
\end{asm}

We consider the linear-Gaussian observation model
\[
  X_0\sim \mathcal N(m_0,\Sigma_0),
  \qquad
  y\mid X_0=x \sim \mathcal N(Ax,R),
\]
where $X_0\in\mathbb R^d$ is the initial random variable, $y\in\mathbb R^m$ is the observation, $A\in\mathbb R^{m\times d}$ is the linear observation matrix, $R\in\mathbb R^{m\times m}$ is the positive-definite observation-noise covariance, and $m_0\in\mathbb R^d$ and $\Sigma_0\in\mathbb R^{d\times d}$ are the initial mean and positive-definite covariance, respectively. We use the VP forward diffusion
\[
  \dd X_t=-\frac12\beta(t)X_t\dd t+\sqrt{\beta(t)}\dd W_t.
\]
An idealized additive-gradient proxy, motivated by training-free guidance, is used as an example for explicitly computing the switching function; the numerical solution is given in \S~\ref{sec:ch6-spa}.
\subsection{Linear-Gaussian Setting, Proxy Guidance, and Error-Source Strength}
\label{sec:ch6-tf-tilde}

Under Assumption~\ref{asp:exact-uncond}, consider the additive-gradient proxy:
\begin{equation}
  \nabla\log\tilde\ell_t(x)
  =
  \nabla\log\ell_t(x)+s(t)\,\nabla\log\ell_0(x),
  \qquad
  \tilde\ell_t(x)\propto \ell_t(x)\,\ell_0(x)^{s(t)}.
  \label{eq:ch6-tf-tilde}
\end{equation}
Here $s(t)\geq0$ is a prescribed guidance strength.  The proxy is motivated by UG/FreeDoM but includes the exact likelihood score as a reference term; Table~\ref{tab:tilde-literature} lists the related proxy families.  Its substitution error is
\begin{equation}
  m_t(x)=\frac{\tilde\ell_t(x)}{\ell_t(x)},
  \qquad
  \nabla\log m_t(x)=s(t)\,\nabla\log\ell_0(x).
  \label{eq:ch6-tf-m}
\end{equation}
Let $\ell_0(x)=p(y\mid X_0=x)$ and define
\[
  B:=A^\top R^{-1}A,
  \qquad
  c:=A^\top R^{-1}y.
\]
Then $\nabla\log\ell_0(x)=c-Bx$. The gradient of the true conditional likelihood, $\nabla\log\ell_t=d_t-D_tx$, is given in \S~\ref{sec:ch6-exact-likelihood}.

\begin{prop}[Explicit Gaussian form of the forward process]
\label{prop:forward-gaussian}
Let
\begin{equation}
  \chi_t:=\exp\!\Bigl(-\frac12\int_0^t\beta(s)\dd s\Bigr).
  \label{eq:def-chi}
\end{equation}
Then the forward process $X_t$ has the Gaussian distribution
\begin{equation}
  X_t\sim\mathcal N(\chi_t m_0,C_t),
  \qquad
  C_t:=\chi_t^2\Sigma_0+(1-\chi_t^2)I_d.
  \label{eq:forward-gaussian}
\end{equation}
Consequently, its score function is
\begin{equation}
  \nabla\log p_t(x)=-C_t^{-1}(x-\chi_t m_0),
  \qquad
  C_t=\chi_t^2\Sigma_0+(1-\chi_t^2)I_d.
  \label{eq:forward-score}
\end{equation}
\end{prop}

\begin{proof}
See Appendix~\ref{app:gaussian-calculations}.
\end{proof}

We next substitute the proxy-guidance term into the reverse diffusion equation, obtaining the affine drift and Gaussian moment equations of the proxy reverse system. This makes the error-source strength $J_t$ an explicit function of the mean, covariance, and observation matrix.

Under Assumption~\ref{asp:exact-uncond} and~\eqref{eq:ch6-tf-tilde}, the proxy reverse drift in Section~2 is based on
\[
\nabla\log p_t+\nabla\log\ell_t+\nabla\log m_t
=\nabla\log p_t+\nabla\log\tilde\ell_t.
\]
Thus,
\begin{equation}
  \dd\tilde Y_t=
  \Bigl[-\frac12\beta(t)\tilde Y_t
  -\beta(t)\bigl(\nabla\log p_t(\tilde Y_t)+\nabla\log\ell_t(\tilde Y_t)+s(t)\nabla\log\ell_0(\tilde Y_t)\bigr)\Bigr]\dd t
  +\sqrt{\beta(t)}\dd\overleftarrow W_t.
  \label{eq:approx-reverse-gaussian}
\end{equation}
Substituting~\eqref{eq:forward-score}, $\nabla\log\ell_t=d_t-D_tx$, and $\nabla\log\ell_0=c-Bx$, gives the affine drift
\begin{equation}
  \begin{aligned}
    b_t(x)&=M_tx+r_t,\\
    M_t&:=\beta(t)\Bigl(C_t^{-1}+D_t+s(t)B-\frac12I_d\Bigr),\\
    r_t&:=-\beta(t)\bigl(\chi_tC_t^{-1}m_0+d_t+s(t)c\bigr).
  \end{aligned}
  \label{eq:M-r-tf}
\end{equation}
Once $D_t$ and $d_t$ are given in \S~\ref{sec:ch6-exact-likelihood}, the coefficients in~\eqref{eq:M-r-tf} are determined by $t$ and $\beta(\cdot)$.

\begin{prop}[Moment equations for the proxy reverse system]
  \label{prop:moment-ode}
  Let $\tilde q_t$ be the density of~\eqref{eq:approx-reverse-gaussian}, and define
  \[
    \mu_t:=\E_{\tilde q_t}[X],
    \qquad
    \Sigma_t:=\mathrm{Cov}_{\tilde q_t}(X).
  \]
  Then $\mu_t$ and $\Sigma_t$ satisfy the terminal-value ODEs
  \begin{equation}
    \mu_t'=M_t\mu_t+r_t,
    \qquad\text{with $M_t,r_t$ as in~\eqref{eq:M-r-tf}},
    \qquad\mu_T=0,
    \label{eq:mu-ode}
  \end{equation}
  and
  \begin{equation}
    \Sigma_t'=M_t\Sigma_t+\Sigma_tM_t^\top-\beta(t)I_d,
    \qquad\Sigma_T=I_d.
    \label{eq:sigma-ode}
  \end{equation}
\end{prop}

\begin{proof}
See Appendix~\ref{app:gaussian-calculations}.
\end{proof}

By~\eqref{eq:ch6-tf-m} and~\eqref{eq:A-J-C},
\begin{equation}
  J_t=\int\tilde q_t(x)|\nabla\log m_t(x)|^2\dd x
  =s(t)^2\int\tilde q_t(x)|c-Bx|^2\dd x.
  \label{eq:J-def-example}
\end{equation}

\begin{prop}[$J_t$ under training-free gradient guidance]
  \label{prop:Jt-explicit}
  Let $\mu_t$ and $\Sigma_t$ be the moments of~\eqref{eq:approx-reverse-gaussian}, satisfying~\eqref{eq:mu-ode}--\eqref{eq:sigma-ode} with the drift coefficients in~\eqref{eq:M-r-tf}. Then
  \begin{equation}
    J_t=s(t)^2\Bigl(\operatorname{tr}(B\Sigma_tB^\top)+|c-B\mu_t|^2\Bigr).
    \label{eq:J-gaussian-tf}
  \end{equation}
  Equivalently, with $\Delta_t^{\mathrm{tf}}:=s(t)B$ and $\delta_t^{\mathrm{tf}}:=s(t)c$,
  \[
    J_t=\operatorname{tr}\bigl((\Delta_t^{\mathrm{tf}})^\top\Sigma_t\Delta_t^{\mathrm{tf}}\bigr)
    +|\delta_t^{\mathrm{tf}}-\Delta_t^{\mathrm{tf}}\mu_t|^2.
  \]
\end{prop}

\begin{proof}
Expand $\nabla\log m_t(x)=s(t)(c-Bx)$ directly, as in the proof of Corollary~\ref{cor:closed-A-J}.
\end{proof}
\subsection{One-Dimensional and High-Dimensional Linear-Gaussian Closed Systems}
\label{sec:ch6-closed-system}

We first identify a cumulative-noise invariance in one dimension, then derive the likelihood score, evaluation coefficients, and switching function in general dimension.

\subsubsection{Scalar Degeneracy}

Bang-bang structure alone does not determine a unique switching location.  If all state quantities evolve only through the cumulative energy
\[
  h_t=\int_0^t\beta(s)\dd s,
\]
then $J_t=\bar J(h_t)$ and $A_t=\bar A(h_t)$.  The change of variables $h=h_t$ gives
\begin{equation}
  \overline{k}_0=C_\varepsilon\int_0^C\bar J(h)\exp\!\left(-\int_0^h\bar A(r)\dd r\right)\dd h.
  \label{eq:scalar-explicit-value}
\end{equation}
The objective depends only on the total budget $C$, rather than on where that budget is placed in time.  Consequently, every feasible control with $0\leq\beta(t)\leq\beta_{\max}$ and $\int_0^T\beta(t)\dd t=C$ attains the same objective.  A bang-bang control is therefore optimal, but it is not uniquely optimal.  The scalar moment equations and the derivation of \eqref{eq:scalar-explicit-value} are given in Appendix~\ref{app:scalar-gaussian}.  This time-change degeneracy also holds in higher dimensions whenever all coefficients and state trajectories depend only on cumulative noise.  Increasing dimension alone does not remove it; meaningful pulse-location selection requires explicit time dependence, such as a time-varying guidance profile, or another mechanism that breaks time-change invariance.

\subsubsection{High-Dimensional True Likelihood, Conditional Density, and Switching Function}
\label{sec:ch6-exact-likelihood}

We now turn to general dimension $d$.  Under Assumption~\ref{asp:exact-uncond}, Proposition~\ref{prop:forward-gaussian} already gives the forward marginal $p_t$.  For subsequent computations, we record the explicit true conditional likelihood $\ell_t(x)=p(y\mid X_t=x)$; its derivation is provided in Appendix~\ref{prop:exact-likelihood-gaussian}.  Define
\[
  L_t:=\chi_t\Sigma_0C_t^{-1},\qquad b_t:=m_0-\chi_t^2\Sigma_0C_t^{-1}m_0,
\]
\[
  S_t:=\Sigma_0-\chi_t^2\Sigma_0C_t^{-1}\Sigma_0,\qquad R_t:=R+AS_tA^\top.
\]
Then
\[
  \ell_t(x)=\frac{\exp\!\left[-\tfrac12\bigl(y-A(L_tx+b_t)\bigr)^\top R_t^{-1}\bigl(y-A(L_tx+b_t)\bigr)\right]}
  {(2\pi)^{m/2}(\det R_t)^{1/2}},
\]
and
\[
  \nabla\log\ell_t(x)=d_t-D_tx,\qquad
  D_t:=L_t^\top A^\top R_t^{-1}AL_t,\qquad
  d_t:=L_t^\top A^\top R_t^{-1}(y-Ab_t).
\]
The exact conditional density remains Gaussian, $q_t=\mathcal N(\nu_t,\Pi_t)$, with the terminal-value moment equations given in Appendix~\ref{prop:exact-q-gaussian}.

For training-free gradient guidance, define
\begin{align}
F_\mu(\chi,C,\mu,t)&:=\bigl(C^{-1}+D_t+s(t)B-\tfrac12I_d\bigr)\mu-\chi C^{-1}m_0-d_t-s(t)c,\label{eq:Fmu}\\
F_\Sigma(C,\Sigma,t)&:=\bigl(C^{-1}+D_t+s(t)B-\tfrac12I_d\bigr)\Sigma+\Sigma\bigl(C^{-1}+D_t+s(t)B-\tfrac12I_d\bigr)^\top-I_d.\label{eq:Fsigma}
\end{align}
Then the proxy moments in \eqref{eq:mu-ode}--\eqref{eq:sigma-ode} can be written as
\begin{equation}
  \mu_t'=\beta(t)F_\mu(\chi_t,C_t,\mu_t,t),\qquad
  \Sigma_t'=\beta(t)F_\Sigma(C_t,\Sigma_t,t).
  \label{eq:mu-sigma-reduced}
\end{equation}

\begin{coro}[Computable evaluation coefficient and error-source strength]
\label{cor:closed-A-J}
Let the exact conditional density be $q_t=\mathcal N(\nu_t,\Pi_t)$, as in Appendix Proposition~\ref{prop:exact-q-gaussian}.  Then $q_t$ satisfies the LSI~\eqref{eq:lsi}.  By Proposition~\ref{prop:lsi-sufficient}(i),
\[
  \alpha_t=\frac{2}{\lambda_{\max}(\Pi_t)},
  \qquad
  -\nabla^2\log q_t=\Pi_t^{-1},
\]
where $\alpha_t$ uses the LSI normalization in~\eqref{eq:lsi}.  Hence the evaluation coefficient is
\begin{equation}
  A_t=\left(\frac12-\varepsilon\right)\alpha_t
  =\frac{1-2\varepsilon}{\lambda_{\max}(\Pi_t)}.
  \label{eq:A-closed}
\end{equation}
Under \textbf{training-free gradient guidance}~\eqref{eq:ch6-tf-m}, define
\begin{equation}
  \Delta_t^{\mathrm{tf}}:=s(t)B,
  \qquad
  \delta_t^{\mathrm{tf}}:=s(t)c.
  \label{eq:Delta-delta-tf}
\end{equation}
Then
\begin{equation}
  J_t=\operatorname{tr}\bigl((\Delta_t^{\mathrm{tf}})^\top\Sigma_t\Delta_t^{\mathrm{tf}}\bigr)
  +|\delta_t^{\mathrm{tf}}-\Delta_t^{\mathrm{tf}}\mu_t|^2,
  \label{eq:J-closed-tf}
\end{equation}
which agrees with \eqref{eq:J-gaussian-tf}.
\end{coro}

\begin{proof}
Equation~\eqref{eq:A-closed} follows from Proposition~\ref{prop:lsi-sufficient}(i).  By~\eqref{eq:ch6-tf-m},
$\nabla\log m_t(x)=s(t)(c-Bx)=\delta_t^{\mathrm{tf}}-\Delta_t^{\mathrm{tf}}x$.
Substitution into $J_t=\mathbb E_{\tilde q_t}|\nabla\log m_t|^2$ gives~\eqref{eq:J-closed-tf}.
\end{proof}

By Corollary~\ref{cor:closed-A-J}, the evaluation quantities in Section~2 become a finite-dimensional, computable control system.  Its state is $(w_t,\chi_t,C_t,\mu_t,\Sigma_t,\nu_t,\Pi_t)$, where
\begin{equation}
  w_t'=-\frac{1-2\varepsilon}{\lambda_{\max}(\Pi_t)}\beta(t)w_t,\qquad w_0=1.
  \label{eq:w-closed}
\end{equation}
Together with \eqref{eq:chi-ode}, \eqref{eq:C-ode}, \eqref{eq:mu-sigma-reduced}, \eqref{eq:nu-ode}, and \eqref{eq:Pi-ode}, the surrogate objective is
\begin{equation}
\min_{\beta(\cdot)}\mathcal J_G[\beta]=C_\varepsilon\int_0^T\beta(t)w_t\left[\operatorname{tr}\bigl((\Delta_t^{\mathrm{tf}})^\top\Sigma_t\Delta_t^{\mathrm{tf}}\bigr)+|\delta_t^{\mathrm{tf}}-\Delta_t^{\mathrm{tf}}\mu_t|^2\right]\dd t,
\label{eq:gaussian-control-problem}
\end{equation}
subject to $0\le\beta(t)\le\beta_{\max}$ and $\int_0^T\beta(t)\dd t=C$.

\begin{thm}[Explicit switching function]
\label{thm:gaussian-pmp}
Let $\beta^*(\cdot)$ be a normal optimal schedule for problem~\eqref{eq:gaussian-control-problem}, under the regularity assumptions of the classical PMP.  In particular, assume that $\lambda_{\max}(\Pi_t)$ is simple along the trajectory so that the coefficient in~\eqref{eq:w-closed} is differentiable in the covariance.  Then there exist adjoint variables
\[
  p_t^w,\quad p_t^\chi,\quad P_t^C,\quad p_t^\mu,\quad P_t^\Sigma,\quad p_t^\nu,\quad P_t^\Pi
\]
and a budget multiplier $\lambda\in\mathbb R$ such that the Hamiltonian has the affine form
\begin{equation}
  \mathcal H_G=\beta(t)\,\Xi_t,
  \label{eq:gaussian-hamiltonian}
\end{equation}
where
\begin{align}
\Xi_t
&:=C_\varepsilon w_t\Bigl(\operatorname{tr}\bigl((\Delta_t^{\mathrm{tf}})^\top\Sigma_t\Delta_t^{\mathrm{tf}}\bigr)+|\delta_t^{\mathrm{tf}}-\Delta_t^{\mathrm{tf}}\mu_t|^2\Bigr)
-\frac{1-2\varepsilon}{\lambda_{\max}(\Pi_t)}p_t^w w_t
-\frac12p_t^\chi\chi_t\notag\\
&\quad+\langle P_t^C,I_d-C_t\rangle
+\langle p_t^\mu,F_\mu(\chi_t,C_t,\mu_t,t)\rangle
+\langle P_t^\Sigma,F_\Sigma(C_t,\Sigma_t,t)\rangle\notag\\
&\quad+\left\langle p_t^\nu,\Bigl(C_t^{-1}+D_t-\frac12I_d\Bigr)\nu_t-\chi_tC_t^{-1}m_0-d_t\right\rangle\notag\\
&\quad+\left\langle P_t^\Pi,\Bigl(C_t^{-1}+D_t-\frac12I_d\Bigr)\Pi_t+\Pi_t\Bigl(C_t^{-1}+D_t-\frac12I_d\Bigr)^\top-I_d\right\rangle+\lambda.
\label{eq:gaussian-switch}
\end{align}
Consequently, the optimal control satisfies
\begin{equation}
  \beta^*(t)=
  \begin{cases}
    0, & \Xi_t>0,\\
    \beta_{\max}, & \Xi_t<0,
  \end{cases}
  \qquad \text{for a.e. }t\in[0,T].
  \label{eq:gaussian-bangbang}
\end{equation}
\end{thm}

\begin{proof}
By Corollary~\ref{cor:closed-A-J}, all coefficients are completely parameterized by the finite-dimensional state
\[
  (w_t,\chi_t,C_t,\mu_t,\Sigma_t,\nu_t,\Pi_t).
\]
Applying PMP to this state gives $\dot p=-\partial_z\mathcal H_G$, where $z$ is the displayed state.  The mixed endpoint conditions give $p_T^w=p_T^\chi=0$, $P_T^C=0$, and $p_0^\mu=P_0^\Sigma=p_0^\nu=P_0^\Pi=0$, with vector or matrix zeros as appropriate.  Repeated maximal eigenvalues require a nonsmooth PMP formulation and are not covered by this differentiable statement.  Since every state equation is affine in the control $\beta(t)$, the Hamiltonian necessarily has the form~\eqref{eq:gaussian-hamiltonian}, which yields~\eqref{eq:gaussian-bangbang}.
\end{proof}
\subsection{High-Dimensional Numerical Procedures: SPA/MSA and Six Proxy Examples}
\label{sec:ch6-spa}

We now solve the high-dimensional linear-Gaussian control problem numerically.  The preceding subsection writes the true conditional density, proxy error source, and switching function as a closed system, but the bang-bang form supplied by PMP can still be complicated: it says only that the optimum switches between $0$ and $\beta_{\max}$; it does not directly specify how many pulses to use or where to place each pulse, and a grid implementation can even yield many small switching intervals.  Schedules with many switches can be difficult to implement.  We therefore consider whether a small number of full-amplitude pulse rules can replace the general bang-bang solution while losing little of the improvement in $\overline{k}_0$.  Specifically, SPA \cite{betts2021spa} searches the pulse parameters of single- and double-pulse bang-bang candidates of the form~\eqref{eq:gaussian-bangbang}, while MSA approximates the PMP-induced grid bang-bang solution without pre-specifying the number of pulses.  The numerical gap between the two will provide the basis for the practical rules in Section~4.

We use two low-dimensional candidate families.  The first is the full-amplitude single-pulse family
\begin{equation}
  \beta_\sigma^{\mathrm{sp}}(t)=\beta_{\max}\mathbf 1_{[\sigma,\sigma+\tau)}(t),
  \qquad \tau=\frac{C}{\beta_{\max}},\quad \sigma\in[0,T-\tau].
  \label{eq:single-pulse-family}
\end{equation}
The second is the full-amplitude double-pulse family
\begin{equation}
\begin{aligned}
  \beta_{\sigma_1,\sigma_2,\tau_1,\tau_2}^{\mathrm{dp}}(t)
  &=\beta_{\max}\mathbf 1_{[\sigma_1,\sigma_1+\tau_1)}(t)
    +\beta_{\max}\mathbf 1_{[\sigma_2,\sigma_2+\tau_2)}(t),\\
  \tau_1+\tau_2&=\frac{C}{\beta_{\max}},\qquad \tau_1>0,\quad\tau_2>0,\\
  0&\leq\sigma_1,\qquad \sigma_2+\tau_2\leq T,\\
  \sigma_2&\geq\sigma_1+\tau_1+\tau_g,\qquad \tau_g>0.
\end{aligned}
\label{eq:dual-pulse-family}
\end{equation}
Here $\tau_g$ is the gap between the two pulses and $\tau_1,\tau_2$ are their widths.  Thus the objective over these candidate families is
\[
  \inf_{\beta\in\mathcal R^{\mathrm{sp},\mathrm{dp}}}\mathcal J_G(\beta),
  \qquad
  \mathcal R^{\mathrm{sp},\mathrm{dp}}:=\{\beta_\sigma^{\mathrm{sp}}\}\cup\{\beta_{\sigma_1,\sigma_2,\tau_1,\tau_2}^{\mathrm{dp}}\}.
\]
Within these families, SPA searches the optimal pulse parameters for a fixed pulse count.  As a reference, MSA approximates the more flexible PMP switching structure over grid bang-bang controls and compares its resulting $\overline{k}_0$ with SPA.

We first consider the time-varying powered frozen likelihood $\tilde\ell_t=\ell_0^{\gamma(t)}$ with the decreasing cosine profile $\gamma(t)=1+0.7\cos(\pi t/T)$.  The isotropic Gaussian example uses $d=10$, $m_0=0$, $\Sigma_0=0.4I_{10}$, $A=I_{10}$, $R=I_{10}$, $y=1.5e_1$, $\varepsilon=0.1$, $T=1$, $C=1.2$, and $\beta_{\max}=4$.  Both reverse processes start from $\mathcal N(0,I_{10})$ as specified in Section~2.  For this proxy, the drift coefficients are
\[
M_t=\beta(t)\bigl(C_t^{-1}+\gamma(t)B-\tfrac12I_{10}\bigr),\qquad
r_t=-\beta(t)\bigl(\chi_t C_t^{-1}m_0+\gamma(t)c\bigr),
\]
and the source term in~\eqref{eq:A-J-C} is computed with $\Delta_t=\gamma(t)B-D_t$ and $\delta_t=\gamma(t)c-d_t$:
\[
J_t=\operatorname{tr}(\Delta_t\Sigma_t\Delta_t^\top)+|\delta_t-\Delta_t\mu_t|^2.
\]
The true likelihood coefficients $D_t,d_t$ are not multiplied by $\gamma(t)$.  Isotropy reduces the covariance equations to scalar equations and the mean to its component along $e_1$, without changing the ten-dimensional objective.

On the single-pulse family~\eqref{eq:single-pulse-family}, a bounded Brent search, including both endpoints, minimizes the objective computed from the moment equations.  For MSA, we differentiate the complete discretized objective, including the dependence of $A_t$ and $J_t$ on the controlled moments.  On 2,400 equal time cells, each bang-bang update activates the 720 cells with the lowest gradient values, so the budget is exactly $720\times4/2400=1.2$.  A safeguarded line search is used between successive updates, and the best feasible bang-bang candidate is retained over six initializations, including pulse and random starts.

\begin{figure}[H]
  \centering
  \includegraphics[width=0.92\textwidth]{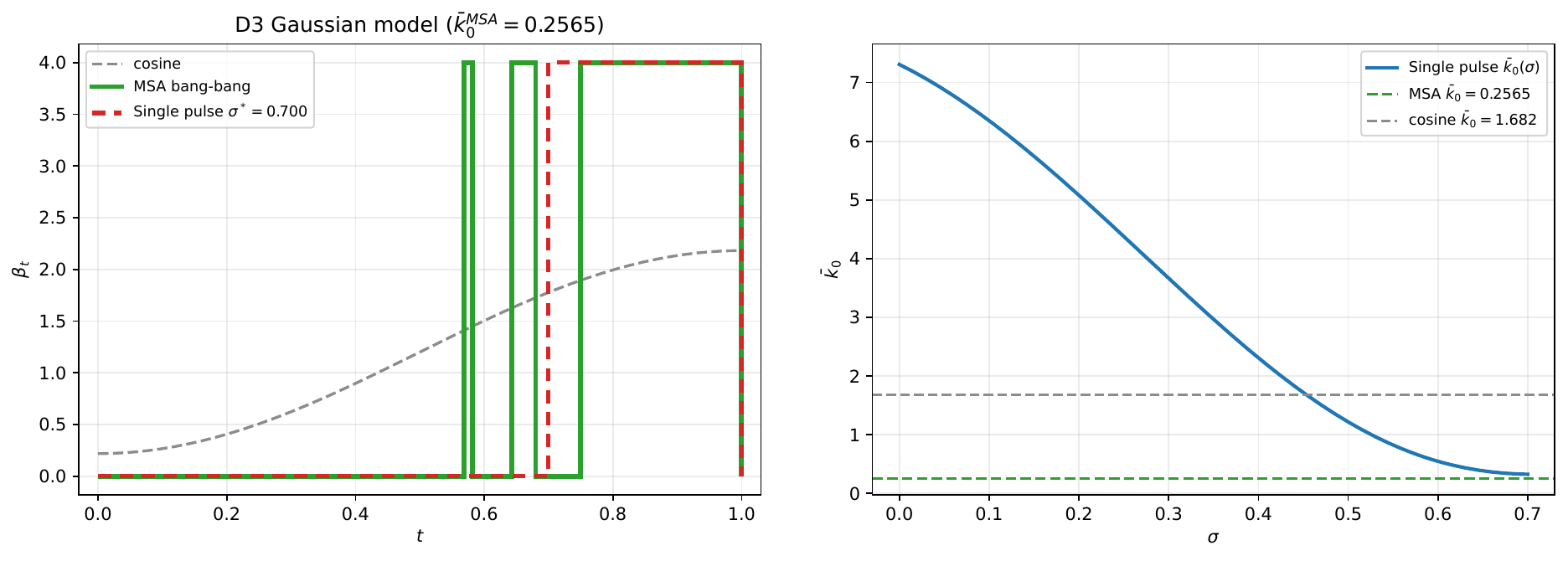}
  \caption{Isotropic ten-dimensional Gaussian example with $\gamma(t)=1+0.7\cos(\pi t/T)$: MSA bang-bang schedule (green), optimal single pulse within the searched family (red dashed), and the budget-matched cosine baseline (gray dashed).  The right panel evaluates the single-pulse objective from the Gaussian moment equations.  The best single pulse starts at $\sigma^*=0.7$, with width $0.3$; $\overline{k}_0^{\mathrm{single}}\approx0.3265107$, $\overline{k}_0^{\mathrm{MSA}}\approx0.2564928$, and $\overline{k}_0^{\cos}\approx1.6815597$.}
  \label{fig:ch6-spa-d3}
\end{figure}

Figure~\ref{fig:ch6-spa-d3} shows that the best single pulse is placed at the end of the interval, $[0.7T,T]$, under the decreasing cosine guidance profile.  The single-pulse and best tested MSA objectives have a modest absolute gap of approximately $0.07002$; relative to the single-pulse value, MSA is lower by $21.4\%$.  The single pulse and MSA reduce the surrogate objective by approximately $80.6\%$ and $84.7\%$, respectively, relative to the budget-matched cosine control.  An independent adaptive ODE solver gives $\overline{k}_0=0.3265107733$ for the single pulse; a separate integration of the full ten-dimensional matrix moment equations agrees within $4\times10^{-9}$.  Refining the single-pulse integration from 600 to 9,600 cells changes the value from $0.32650536$ to $0.32651075$.  A directional finite-difference check agrees with the automatic gradient within $5\times10^{-10}$.  MSA provides a feasible numerical reference for this comparison.

\medskip\noindent\textbf{MSA noise schedules for six proxies and literature $s(t)$ profiles.}
\phantomsection\label{sec:ch6-msa-all}

\begin{figure}[htbp]
  \centering
  \includegraphics[width=\textwidth]{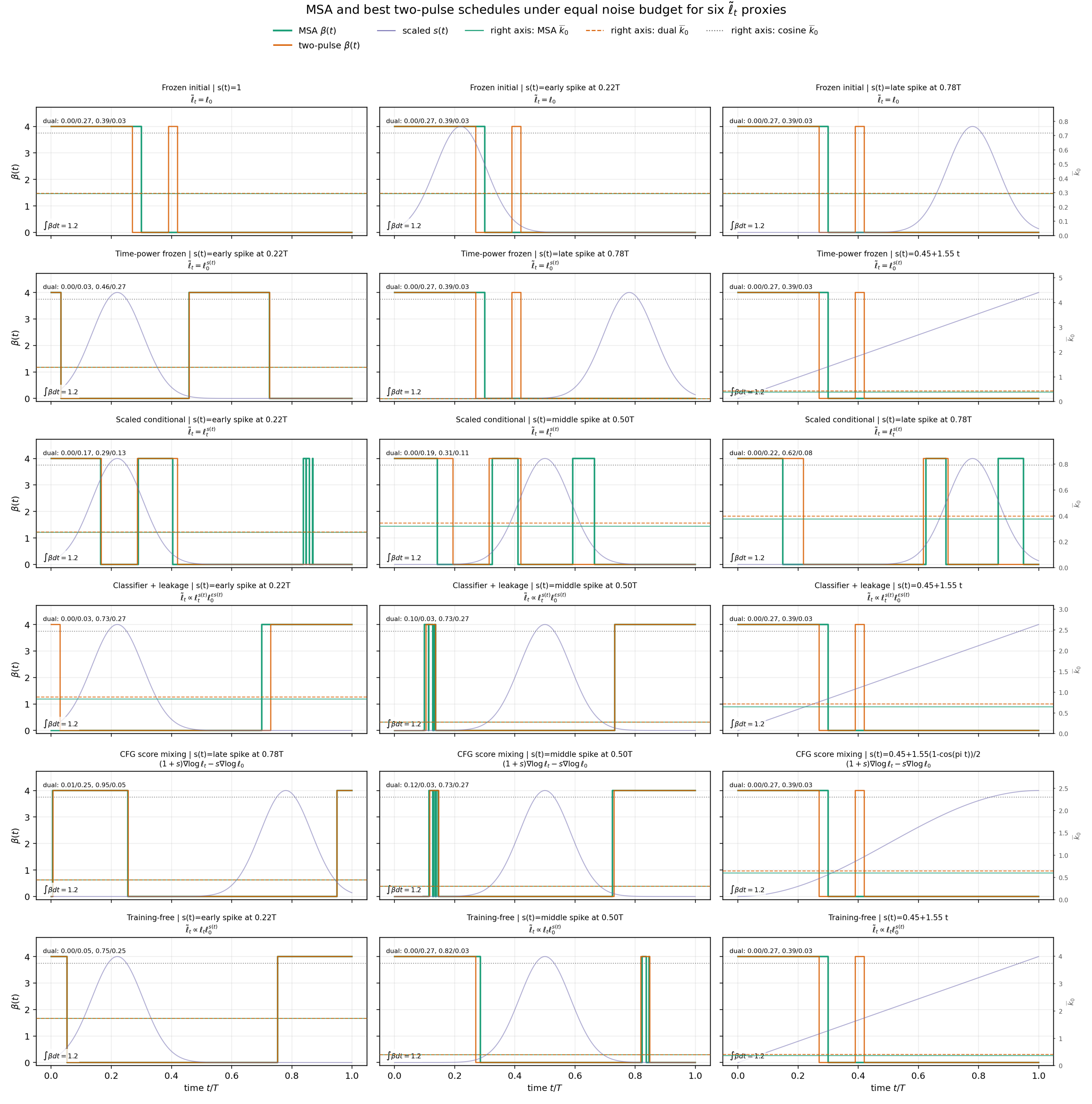}
  \caption{D3 surrogate comparison: noise schedules for six proxy families and their literature $s(t)$ profiles; subplot titles give the proxy abbreviation and the surrogate objective.  Time-varying powered likelihoods can produce multiple windows or a grid-level staircase, while strong constant CFG weights substantially increase the scale of the surrogate objective.}
  \label{fig:ch6-msa-all}
\end{figure}

For the D3 setting ($d=10$, $\Sigma_0=0.4I_{10}$, $r=1$, $\eta=1.5$, $C=1.2$, and $\beta_{\max}=4$), Figure~\ref{fig:ch6-msa-all} compares schedule shapes across six guidance-proxy families.  The guidance-strength profiles enter the fixed evaluation coefficients, and MSA is applied to the resulting surrogate objectives.

Figure~\ref{fig:ch6-msa-all} shows that \textbf{the computed noise shape changes substantially with $\tilde\ell_t$ and $s(t)$}: it is not a single universal terminal pulse.  Relative to the time-varying powered profile in \S~\ref{sec:ch6-spa}, increasing literature profiles often lead MSA to activate in the early or middle part of the interval, while strong constant profiles approach full-amplitude or two-window concentration.  These surrogate examples therefore illustrate pulse-like schedules, whose location varies with the proxy family and guidance-strength profile.  Section~4 consequently does not seek an explicit optimum for general non-Gaussian settings; instead, it distils the observed pulse structure into fixed rules and tests them numerically for practical proxies.
\mainsection{Smoothed Noise-Scheduling Recommendations for Non-Gaussian Data and Practical Proxies}
\label{ch:practical}

Section~3 treated linear-Gaussian models, for which the true likelihood, conditional density, and switching function can be computed explicitly or in finite-dimensional form.  Practical conditional diffusion models, however, involve non-Gaussian settings such as images, text conditioning, inverse-problem observations, and external constraints; there the true likelihood $\ell_t(x)=p(y\mid X_t=x)$ is often intractable and the switching function is difficult to write explicitly.  This section therefore does not seek a closed-form optimal schedule for general non-Gaussian problems.  Instead, for several guidance proxies common in practice, it gives operational noise-scheduling recommendations using the $\overline{k}_0$ surrogate and numerical experiments.
The section proceeds as follows.  It first organizes six common $\tilde\ell_t$ or $\nabla\log\tilde\ell_t$ proxies and reduces the pulse structures observed in the Gaussian experiments of Section~3 to fixed rules (\S~\ref{sec:ch7-rec}); it then explains separately why CFG and training-free gradient guidance can be approximated by a single-pulse placement rule (\S~\ref{sec:ch7-theory}); next, it compares fixed bang-bang schedules with budget-matched cosine schedules using $\overline{k}_0$ on proxy examples and VP grids (\S~\ref{sec:ch7-exp}); finally, it performs class-conditional CFG generation on CIFAR-10 under standard settings to assess empirical FID and guidance-residual load under the pulse rule (\S~\ref{sec:ch7-cifar}).  These rules are practical recommendations, not global optimality guarantees for every non-Gaussian data distribution.  In particular, in finite-step Euler or DDPM sampling, hard bang-bang jumps can further amplify discretization error.  We therefore use hard pulses as a theoretical limit and ablation reference, while the final engineering recommendation uses derivative-bounded smooth windows or monotone smooth curves.

\subsection{Guidance Proxy Families and Noise-Scheduling Recommendations}
\label{sec:ch7-rec}

Table~\ref{tab:tilde-literature} relates practical guidance methods to likelihood proxies.  The bang-bang structure derived in Sections~2 and~3 motivates the following fixed pulse candidates.

\begin{figure}[H]
  \centering
  \includegraphics[width=0.92\textwidth]{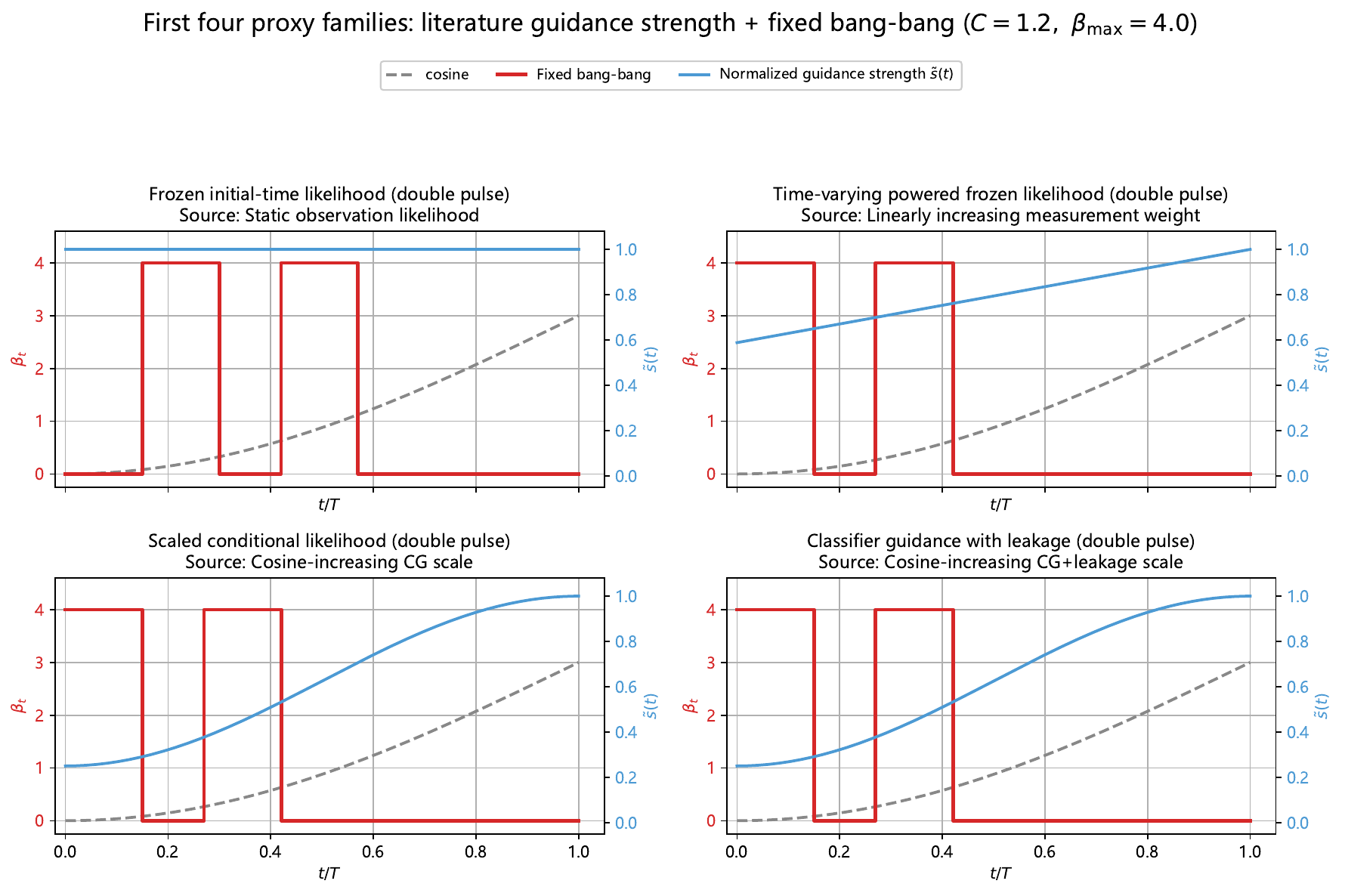}
  \caption{First four proxy families: literature guidance-strength profiles and fixed double-pulse bang-bang schedules ($C=1.2$, $\beta_{\max}=4$).}
  \label{fig:ch7-schedule-shapes}
\end{figure}

\noindent\textbf{Practical recommendation:} in the experiments of this paper, we use \textbf{double-pulse} bang-bang schedules as reproducible default candidates for the first four proxy families---frozen initial-time likelihood, time-varying powered frozen likelihood, scaled conditional likelihood, and classifier guidance with leakage---and \textbf{single-pulse} candidates for the CFG score-mixing proxy and training-free gradient guidance.  Pulse locations and strengths are specified in the following experiments; the detailed $s(t)$ profiles, fixed parameters, and waveforms are given in Tables~\ref{tab:dual-st-profile}--\ref{tab:tilde-families-full} and Figure~\ref{fig:ch7-schedule-shapes} of the numerical-experiment subsection.

\phantomsection\label{sec:ch7-literature}

\begin{table}[H]
  \centering
  \caption{Literature sources for six $\tilde\ell_t$ proxies.}
  \label{tab:tilde-literature}
  \footnotesize
  \setlength{\tabcolsep}{5pt}
  \renewcommand{\arraystretch}{1.45}
  \begin{tabularx}{\textwidth}{>{\raggedright\arraybackslash}p{2.6cm} >{\raggedright\arraybackslash}X >{\raggedright\arraybackslash}p{3.4cm}}
    \toprule
    Proxy family & Literature source and original guidance form & Score proxy used here\\
    \midrule
    Frozen initial-time likelihood & A data-assimilation approximation in which observation information is not updated with $t$: the observation likelihood $\ell_0(x)=p(y\mid X_0=x)$ at $t=0$ replaces $\ell_t$ \cite{evensen2009daf,asch2016da}; in conditional diffusion it can also be viewed as a static encoding of the conditional score. & $\nabla\log\tilde\ell_t=\nabla\log\ell_0$\\
    \addlinespace
    Time-varying powered frozen likelihood & Diffusion posterior sampling and related methods use time-dependent measurement weights \cite{chung2022dps}; constant or increasing guidance strengths are also common in practice. & $\tilde\ell_t=\ell_0^{\gamma(t)}$; $\nabla\log\tilde\ell_t=\gamma(t)\nabla\log\ell_0$\\
    \addlinespace
    Scaled conditional likelihood & Dhariwal--Nichol (2021) \cite{dhariwal2021beat}: add $s(t)\nabla_x\log p_\phi(y\mid x,t)$ to the reverse drift. & $s(t)\nabla\log\ell_t$\\
    \addlinespace
    Classifier guidance with leakage & Dhariwal--Nichol (2021) classifier guidance \cite{dhariwal2021beat}, augmented by $\eta_{\mathrm{leak}}s(t)\nabla\log\ell_0$ to model observation-information leakage in data assimilation \cite{evensen2009daf,asch2016da}; we use $\eta_{\mathrm{leak}}=0.25$ as an ablation. & $s(t)\nabla\log\ell_t+\eta_{\mathrm{leak}}s(t)\nabla\log\ell_0$\\
    \addlinespace
    CFG score-mixing proxy & Ho--Salimans (2022) \cite{ho2022cfg}: $\tilde\epsilon=\epsilon_u+w(\epsilon_c-\epsilon_u)$. & $(1{+}s)\nabla\log\ell_t-s\nabla\log\ell_0$\\
    \addlinespace
    Training-free gradient guidance & Universal Guidance \cite{bansal2023ug} and FreeDoM \cite{yu2023freedom}: add the gradient of an external differentiable constraint to the score. & $\nabla\log\ell_t+s(t)\nabla\log\ell_0$\\
    \bottomrule
  \end{tabularx}
\end{table}

\begin{rem}[Actual CFG and the KL proxy]
Write $s_u=\nabla\log p_t$ and $s_c=\nabla\log p_t(\cdot\mid y)$.  For exact scores, actual CFG with weight $w$ is $s_u+w(s_c-s_u)=s_u+w\nabla\log\ell_t$ and therefore admits the instantaneous proxy $\tilde\ell_t\propto\ell_t^w$.  This does not imply that its full sampling trajectory has the marginals of a single tilted posterior.  The family called the \emph{CFG score-mixing proxy} in our tables instead uses $(1+s)\nabla\log\ell_t-s\nabla\log\ell_0$; it is a separate analytic surrogate and is not algebraically identical to actual CFG.  Comparisons using that family do not directly establish a bound for the practical CIFAR-10 CFG sampler.
\end{rem}
\subsection{Single-Pulse Placement Rules for CFG and Training-Free Gradient Guidance}
\label{sec:ch7-theory}
\label{sec:cfg-tf-invariance}

For the CFG score-mixing proxy and training-free gradient guidance, the explicit guidance-strength factor in the error source suggests a simple window-selection criterion.  This criterion gives candidate pulse locations, which are evaluated numerically in Section~\ref{sec:ch7-exp}.

\subsubsection{Explicit Strength Factor in the Error Source}

For the single-pulse family~\eqref{eq:single-pulse-family}, let the pulse start be $\sigma$ and its width be $\tau=C/\beta_{\max}$.  The error source in the Section~2 objective is
\[
  J_t^\sigma:=\mathbb E_{\tilde q_t^{\beta_\sigma}}
  \bigl|\nabla\log\tilde\ell_t(X_t)-\nabla\log\ell_t(X_t)\bigr|^2,
\]
namely $J_t$ under the single-pulse schedule $\beta_\sigma$.  By~\eqref{eq:k0-formula},
\begin{equation}
  \overline{k}_0[\beta_\sigma]=\int_0^T C_\varepsilon\beta_\sigma(t)J_t^\sigma
  \exp\!\left(-\int_0^t A_r^\sigma\beta_\sigma(r)\dd r\right)\dd t,
  \qquad A_t^\sigma=\left(\frac12-\varepsilon\right)\alpha_t^\sigma,
  \label{eq:k0-single-pulse-explicit}
\end{equation}
where $\alpha_t^\sigma$ is the LSI constant of the exact conditional marginal $q_t^{\beta_\sigma}$.  For $\beta_\sigma(t)=\beta_{\max}\mathbf1_{[\sigma,\sigma+\tau)}(t)$, the control is zero outside the window; hence only $J_t^\sigma$ on $t\in[\sigma,\sigma+\tau)$ directly enters $\overline{k}_0$.

For the two proxy families considered here, $J_t^\sigma$ contains an explicit factor $s(t)^2$.  The CFG score-mixing proxy satisfies
\[
  \nabla\log\tilde\ell_t-\nabla\log\ell_t
  =s(t)\bigl(\nabla\log\ell_t-\nabla\log\ell_0\bigr),
\]
and therefore
\begin{equation}
  J_t^\sigma=s(t)^2\mathbb E_{\tilde q_t^{\beta_\sigma}}
  \bigl|\nabla\log\ell_t(X_t)-\nabla\log\ell_0(X_t)\bigr|^2.
  \label{eq:J-cfg-factor}
\end{equation}
Training-free gradient guidance satisfies
\[
  \nabla\log\tilde\ell_t-\nabla\log\ell_t=s(t)\nabla\log\ell_0,
\]
and hence
\begin{equation}
  J_t^\sigma=s(t)^2\mathbb E_{\tilde q_t^{\beta_\sigma}}
  \bigl|\nabla\log\ell_0(X_t)\bigr|^2.
  \label{eq:J-tf-factor}
\end{equation}
Thus, for both proxies, the error source injected over the active window has the explicit factor $s(t)^2$.  If the single-pulse location is selected only from this explicit-strength term, the integral of $s(t)^2$ over the active window should be minimized:
\begin{equation}
  \mathcal S(\sigma):=\int_\sigma^{\sigma+\tau}s(t)^2\dd t,
  \qquad 0\leq\sigma\leq T-\tau.
  \label{eq:explicit-s-window}
\end{equation}
We call a window minimizing~\eqref{eq:explicit-s-window} a low-$s(t)$ window.

\subsubsection{Computing the Low-$s(t)$ Window}

If $s$ is differentiable, Leibniz's rule gives
\begin{equation}
  \mathcal S'(\sigma)=s(\sigma+\tau)^2-s(\sigma)^2.
  \label{eq:S-window-derivative}
\end{equation}
Several common profiles follow immediately.  If $s(t)$ is increasing, then $\mathcal S'(\sigma)\geq0$ and the minimizer is $\sigma=0$.  If $s(t)$ is decreasing, then $\mathcal S'(\sigma)\leq0$ and the minimizing window is $\sigma=T-\tau$.  If $s(t)$ is constant, then $\mathcal S(\sigma)=\tau s^2$ is independent of $\sigma$ and placement is degenerate; we set $\sigma=0$ by convention.  For interval guidance or a semantic window, \eqref{eq:explicit-s-window} selects a window with the smallest overlap with the active guidance region.

\begin{table}[htbp]
  \centering
  \caption{CFG/training-free gradient guidance: single-pulse start $\sigma$ from the explicit-strength window $\mathcal S(\sigma)$.}
  \label{tab:pulse-data-dep}
  \footnotesize
  \setlength{\tabcolsep}{4pt}
  \renewcommand{\arraystretch}{1.35}
  \begin{tabularx}{\textwidth}{>{\raggedright\arraybackslash}p{3.0cm} >{\centering\arraybackslash}p{2.2cm} >{\raggedright\arraybackslash}X}
    \toprule
    Type of $s(t)$ & $\sigma$ & Mathematical basis\\
    \midrule
    Constant $w$ or $\lambda$ & $\sigma=0$ & $\mathcal S(\sigma)=\tau s^2$ is location-degenerate; the initial window is the default implementation.\\
    Wang-type linear/cosine increasing & $\sigma=0$ & $s(t)$ is increasing, so \eqref{eq:S-window-derivative} gives $\mathcal S'(\sigma)\geq0$.\\
    Late-interval CFG & $\sigma=0$ & For the listed $\tau=0.3T$, the initial window fits before $0.34T$ and has zero strength load.\\
    UG-type / linear decay & $\sigma=T-\tau$ & $s(t)$ is decreasing, so \eqref{eq:S-window-derivative} gives $\mathcal S'(\sigma)\leq0$.\\
    FreeDoM semantic window & $\sigma=0$ & For $\tau=0.3T$, the early and late windows tie and each overlaps the active interval by $0.05T$; the early window is a convention.\\
    \bottomrule
  \end{tabularx}
\end{table}

\begin{coro}[Single-pulse placement heuristic]
\label{cor:cfg-tf-fixed-rule}
Within the explicit-strength proxy approximation, for the CFG score-mixing proxy and training-free gradient guidance, use the full-amplitude single pulse $\beta_\sigma$ with $\tau=C/\beta_{\max}$ under the fixed $s(t)$ profiles specified subsequently, and take the placement candidate
\[
  \sigma\in\arg\min_{0\leq u\leq T-\tau}\int_u^{u+\tau}s(t)^2\dd t.
\]
Table~\ref{tab:pulse-data-dep} gives the resulting starts for the listed profiles.
\end{coro}
\subsection{Numerical Verification of the Fixed Scheduling Recommendations}
\label{sec:ch7-exp}

We evaluate the fixed pulse rules for all six proxy families, compare them with budget-matched cosine schedules, and display their waveforms.

\subsubsection{Default Pulse Candidates and Guidance Profiles}
\label{sec:ch7-st-profile}

The Gaussian results motivate pulse candidates whose locations depend on the guidance profile.  We use fixed pulse locations to keep the comparisons simple and reproducible.  The guidance families are motivated by the cited methods; the analytic profiles and numerical constants are experimental choices.  Throughout, $t$ increases in the forward noising direction.  Table~\ref{tab:dual-st-profile} specifies double-pulse candidates for the first four families, Table~\ref{tab:st-profile} specifies single-pulse candidates for the remaining two, and Table~\ref{tab:tilde-families-full} summarizes the rules.

\medskip\noindent\textbf{First four families.}
\phantomsection\label{sec:ch7-dual-st}

\begin{table}[H]
\centering
\caption{Literature $s(t)$/$\gamma(t)$ profiles and recommended double-pulse locations for the first four proxy families.}
\label{tab:dual-st-profile}
\footnotesize
\setlength{\tabcolsep}{4pt}\renewcommand{\arraystretch}{1.35}
\begin{tabularx}{\textwidth}{>{\raggedright\arraybackslash}p{2.6cm} >{\raggedright\arraybackslash}p{2.6cm} >{\raggedright\arraybackslash}X >{\raggedright\arraybackslash}p{3.2cm}}
\toprule
Proxy & Literature & Profile & Double-pulse location\\
\midrule
Frozen initial-time likelihood & Evensen \cite{evensen2009daf}; Asch \cite{asch2016da} & $\tilde\ell_t\equiv\ell_0$ (no time modulation) & Middle interval: $\sigma_1=0.15T$\\
Scaled conditional likelihood & Dhariwal \cite{dhariwal2021beat} & Constant $s=2,4$; or Wang-type cosine-increasing $s(t)=1+(s_{\max}-1)\tfrac{1-\cos(\pi t/T)}2$ \cite{karras2024cfgsched} & Constant: tune only $C$; increasing: $\sigma_1=0$, gap $=0.12T$\\
Classifier guidance with leakage & Dhariwal \cite{dhariwal2021beat}; Evensen \cite{evensen2009daf} & Same $s(t)$ as scaled guidance; $\nabla\log\tilde\ell_t=s(t)\nabla\log\ell_t+\eta_{\mathrm{leak}}s(t)\nabla\log\ell_0$, $\eta_{\mathrm{leak}}=0.25$ & Increasing: $\sigma_1=0$; constant: tune $C$ and treat placement as a candidate\\
Time-varying powered frozen likelihood & Chung DPS \cite{chung2022dps} & Constant $\gamma=1.5$; or $\gamma(t)=1+(\gamma_{\max}-1)t/T$, $\gamma_{\max}=1.7$ & Constant: tune only $C$; increasing: $\sigma_1=0$, gap $=0.12T$\\
\bottomrule
\end{tabularx}
\end{table}

\medskip\noindent\textbf{Remaining two families.}
\phantomsection\label{sec:ch7-cfg-tf-st}

\begin{figure}[H]
  \centering\includegraphics[width=\textwidth]{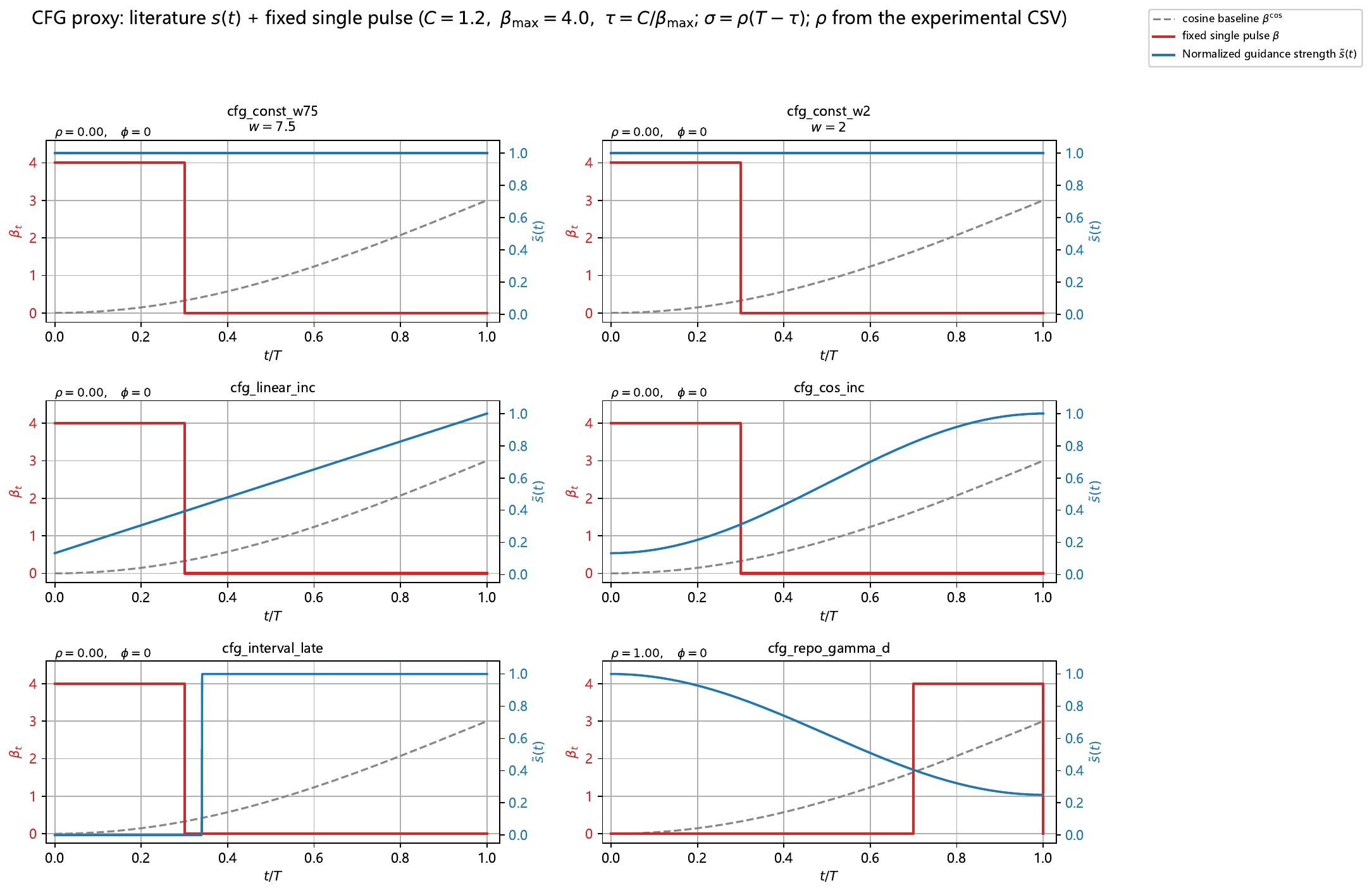}
  \caption{CFG score-mixing proxy: fixed single-pulse bang-bang schedules for the guidance-strength profiles in Table~\ref{tab:st-profile}.}
  \label{fig:ch8-sprofile-cfg}
\end{figure}

\begin{figure}[H]
  \centering\includegraphics[width=\textwidth]{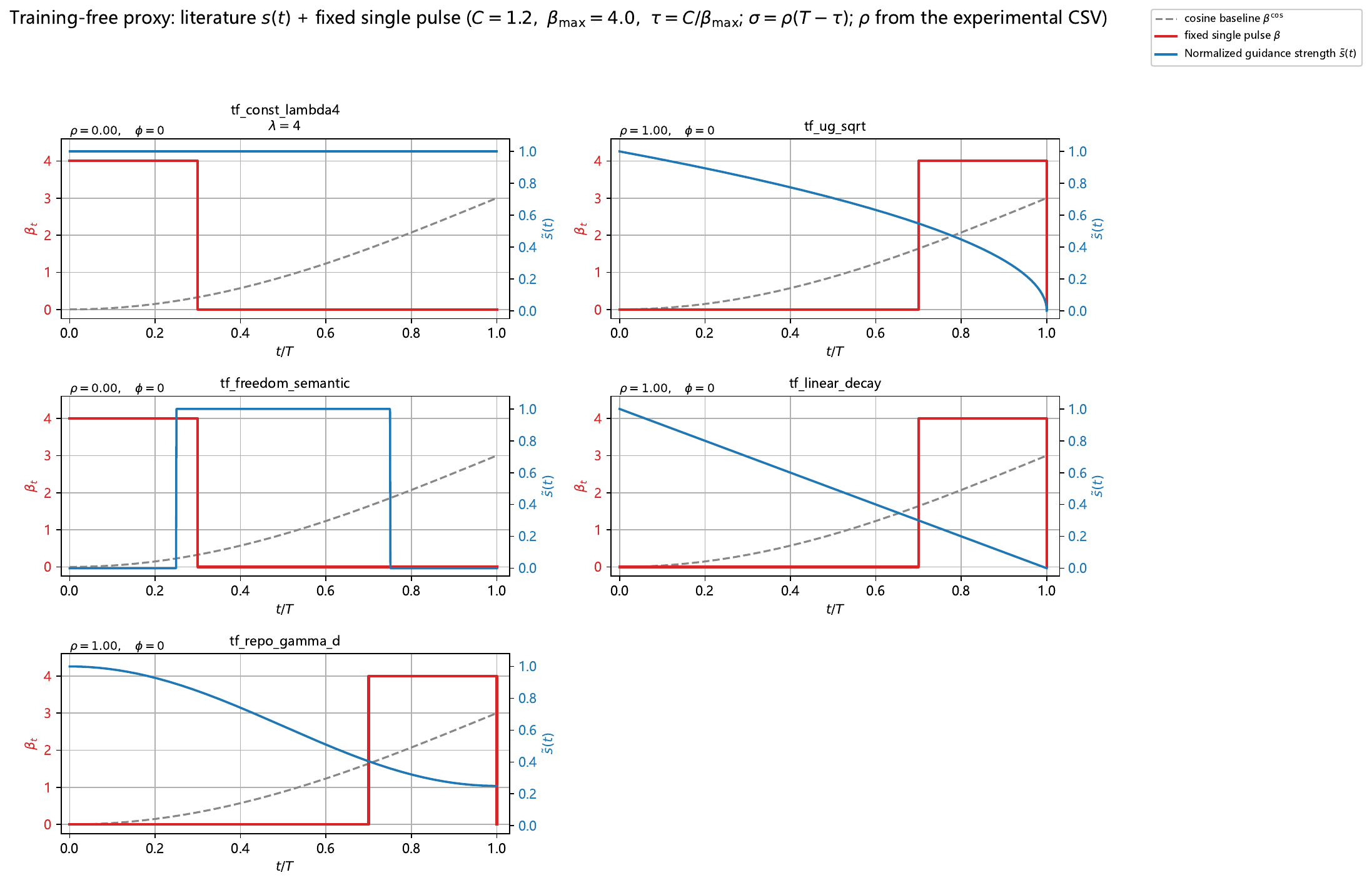}
  \caption{Training-free gradient guidance: fixed single-pulse bang-bang schedules for the guidance-strength profiles in Table~\ref{tab:st-profile}.}
  \label{fig:ch8-sprofile-tf}
\end{figure}

Both use a full-amplitude single pulse ($\tau=C/\beta_{\max}$).  The pulse start $\sigma$ is listed in Table~\ref{tab:st-profile}; its theoretical explanation is in \S~\ref{sec:ch7-theory}, and detailed waveforms are shown in Figures~\ref{fig:ch8-sprofile-cfg}--\ref{fig:ch8-sprofile-tf}.

\begin{table}[H]
\centering
\caption{Literature $s(t)$ profiles and recommended single-pulse start $\sigma$ for the remaining two families.}
\label{tab:st-profile}
\footnotesize
\setlength{\tabcolsep}{4pt}\renewcommand{\arraystretch}{1.35}
\begin{tabularx}{\textwidth}{>{\raggedright\arraybackslash}p{2.4cm} >{\raggedright\arraybackslash}p{2.8cm} >{\raggedright\arraybackslash}X c}
\toprule
Profile & Literature & $s(t)$ & $\sigma$\\
\midrule
\multicolumn{4}{l}{\textit{CFG score-mixing proxy}}\\
Constant $w=7.5$ & Ho--Salimans \cite{ho2022cfg}; Stable Diffusion default & $s\equiv7.5$ & $0$\\
Constant $w=2$ & Ho--Salimans \cite{ho2022cfg}; ImageNet-64 & $s\equiv2$ & $0$\\
Linear increasing & Wang et al. \cite{karras2024cfgsched} & $1+(w_{\max}-1)t/T$, $w_{\max}=7.5$ & $0$\\
Cosine increasing & Wang et al. \cite{karras2024cfgsched} & $1+(w_{\max}-1)\tfrac{1-\cos(\pi t/T)}2$, $w_{\max}=7.5$ & $0$\\
Late interval & Interval guidance \cite{karras2024interval} & $7.5$ if $t/T>0.34$, otherwise $0$ & $0$\\
\midrule
\multicolumn{4}{l}{\textit{Training-free gradient guidance}}\\
Constant $\lambda=4$ & Chung DPS \cite{chung2022dps}; UG constant-$s_0$ ablation \cite{bansal2023ug} & $s\equiv4$ & $0$\\
UG-type & Bansal et al. \cite{bansal2023ug} & $10\sqrt{1-t/T}$ & $T-\tau$\\
FreeDoM semantic window & Yu et al. \cite{yu2023freedom} & $5$ on $[0.25T,0.75T]$, otherwise $0$ & $0$\\
Linear decay & Chung DPS \cite{chung2022dps} & $7.5(1-t/T)$ & $T-\tau$\\
\bottomrule
\end{tabularx}
\end{table}


\begin{table}[H]
\centering
\caption{Six proxy families: gradients, pulse forms, and fixed parameters (summary).}
\label{tab:tilde-families-full}
\footnotesize
\setlength{\tabcolsep}{4pt}\renewcommand{\arraystretch}{1.35}
\begin{tabularx}{\textwidth}{>{\raggedright\arraybackslash}p{2.8cm} >{\raggedright\arraybackslash}X >{\centering\arraybackslash}p{1.8cm} >{\raggedright\arraybackslash}p{3.5cm}}
\toprule
Proxy & $\nabla\log\tilde\ell_t$ & Pulse & Fixed rule\\
\midrule
Frozen initial-time likelihood & $\nabla\log\ell_0$ & Double & $\tilde\ell_t\equiv\ell_0$; $\sigma_1=0.15T$, gap $=0.12T$\\
Time-varying powered frozen likelihood & $\gamma(t)\nabla\log\ell_0$ & Double & Designed profile $\gamma(t)=1+0.7t/T$; $\sigma_1=0$, gap $=0.12T$\\
Scaled conditional likelihood & $s(t)\nabla\log\ell_t$ & Double & Designed cosine-increasing profile; $\sigma_1=0$, gap $=0.12T$\\
Classifier guidance with leakage & $s(t)\nabla\log\ell_t+\eta_{\mathrm{leak}}s(t)\nabla\log\ell_0$ & Double & Same default profile, leakage $\eta_{\mathrm{leak}}=0.25$; $\sigma_1=0$, gap $=0.12T$\\
CFG score-mixing proxy & $(1{+}s)\nabla\log\ell_t-s\nabla\log\ell_0$ & Single & Table~\ref{tab:st-profile}; default cosine-increasing $w(t)$\\
Training-free gradient guidance & $\nabla\log\ell_t+s\nabla\log\ell_0$ & Single & Table~\ref{tab:st-profile}; default UG-type, $\sigma=T-\tau$\\
\bottomrule
\end{tabularx}
\end{table}

\subsubsection{Performance Relative to the Cosine Baseline}
\label{sec:ch7-numerics}

The VP-surrogate benchmark contains 31 named test instances, each evaluated under 24 guidance profiles, for a total of 744 instance--profile combinations.  The six default profiles in Tables~\ref{tab:dual-st-profile} and~\ref{tab:st-profile} define the 186 combinations in the main summary.  These instances are benchmark cases rather than independent statistical replicates.  Both single- and double-pulse values are reported in Appendix Table~\ref{tab:ch7-profile-reconciled}.  For each matched pair, improvement is $100(\overline{k}_0^{\cos}-\overline{k}_0^{\mathrm{candidate}})/\overline{k}_0^{\cos}$; the tables summarize these percentages across instances.

\input{ch7_smooth_stats_table.tex}
\input{ch7_common_baselines_table.tex}

For the six default profiles, the prescribed candidates improve on cosine in 185 of 186 combinations.  Frozen-initial-likelihood guidance has a median improvement of $0.98\%$ (30/31 wins).  The increasing powered-frozen double-pulse candidate improves the metric by a median of $44.37\%$; the cosine-increasing scaled and leakage double-pulse candidates improve it by $94.78\%$ and $83.96\%$.  The cosine-increasing CFG proxy and UG-type training-free single-pulse candidates win in all 31 cases each, with median improvements of $96.02\%$ and $30.92\%$.

These comparisons support the pulse candidates as alternatives to cosine under the default profiles.  The complete single/double comparisons in Appendix Table~\ref{tab:ch7-profile-reconciled} show that single pulses can also outperform the prescribed double pulses in the first four families.  Across all 24 profiles, the prescribed candidates win in 617/744 combinations; constant and interval profiles account for important exceptions.  Smoothing is assessed in the Gaussian comparison in Table~\ref{tab:gaussian-recomputed-defaults}, which retains the default-profile gains while respecting budget and amplitude constraints.

\subsection{Eight-Mode and CIFAR-10 Experiments}
\label{sec:ch7-end2end}

\subsubsection{Eight-Mode Frozen-Initial-Likelihood Toy Experiment}
\label{sec:ch7-multimodal}

We use an eight-mode ring-Gaussian distribution to examine the frozen-initial-likelihood proxy.  The data consist of eight equally weighted Gaussian modes whose centers $\mu_y$ lie on a circle of radius $r=2$, with within-mode standard deviation $\sigma=0.3$.  For a uniform class prior,
\[
\ell_0(x)=p(y\mid X_0=x)=
\frac{\exp(-\|x-\mu_y\|^2/(2\sigma^2))}
{\sum_{j=1}^8\exp(-\|x-\mu_j\|^2/(2\sigma^2))}.
\]
The proxy is $\nabla\log\tilde\ell_t=\nabla\log\ell_0$.  We evaluate both this gradient and the unconditional VP mixture score analytically and integrate the proxy reverse SDE using stochastic Heun updates.  No score model is trained.

We compare a budget-matched cosine schedule, a hard middle double pulse, and a smoothed double pulse.  Here $T=1$, $C=5.7$, and $\beta_{\max}=20$.  Both pulses have width $\tau=C/(2\beta_{\max})=0.1425$, the first starts at $0.15T$, and the gap is $0.12T$.  The smooth schedule convolves the hard windows with a normalized raised-cosine kernel of radius $0.02T$, preserving the budget and amplitude limit.  All three budgets agree with $C$ to within $3\times10^{-12}$.  Sampling starts from a common standard Gaussian law.  Each schedule uses 4,000 physical-time steps and 2,000 samples per repetition, with three repetitions and paired Brownian paths.  We report mode-proportion KL, sliced-$W_1$ using 256 directions, and the number of covered modes.  A separate convergence check uses 500, 1,000, 2,000, and 4,000 physical-time steps against an 8,192-step cumulative-noise-time reference.

\input{ch7_frozen_toy_table.tex}

\begin{figure}[htbp]
  \centering
  \includegraphics[width=\textwidth]{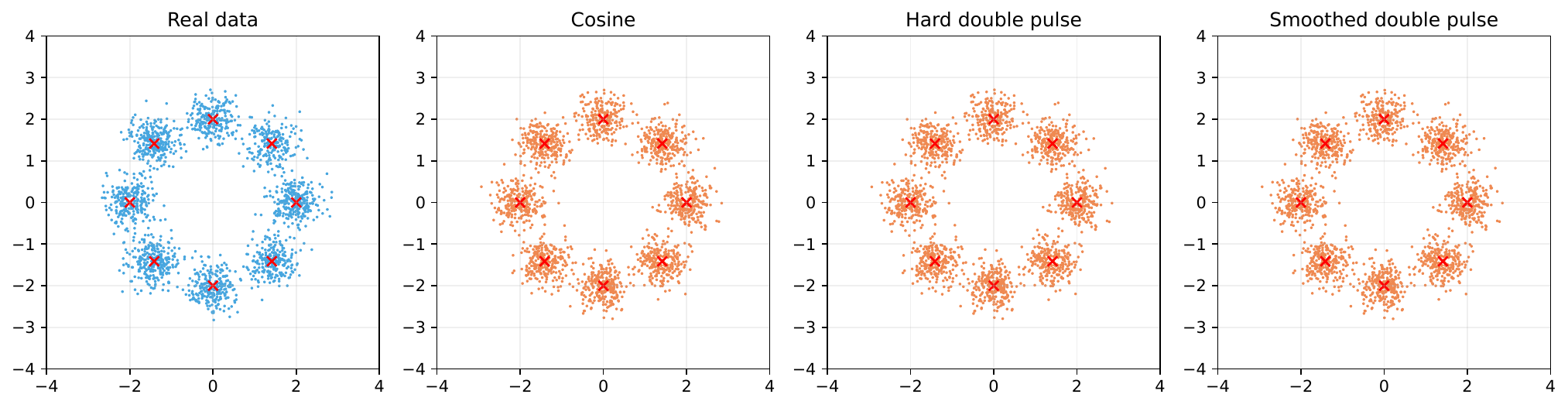}
  \caption{Eight-mode ring-Gaussian toy with the frozen-initial-likelihood proxy: real samples and reverse-SDE generation under the three budget-matched schedules.  Red crosses mark modal centers.  Every schedule covers all eight modes and yields similar terminal dispersion.}
  \label{fig:ch7-frozen-toy}
\end{figure}

\begin{figure}[htbp]
  \centering
  \includegraphics[width=0.85\textwidth]{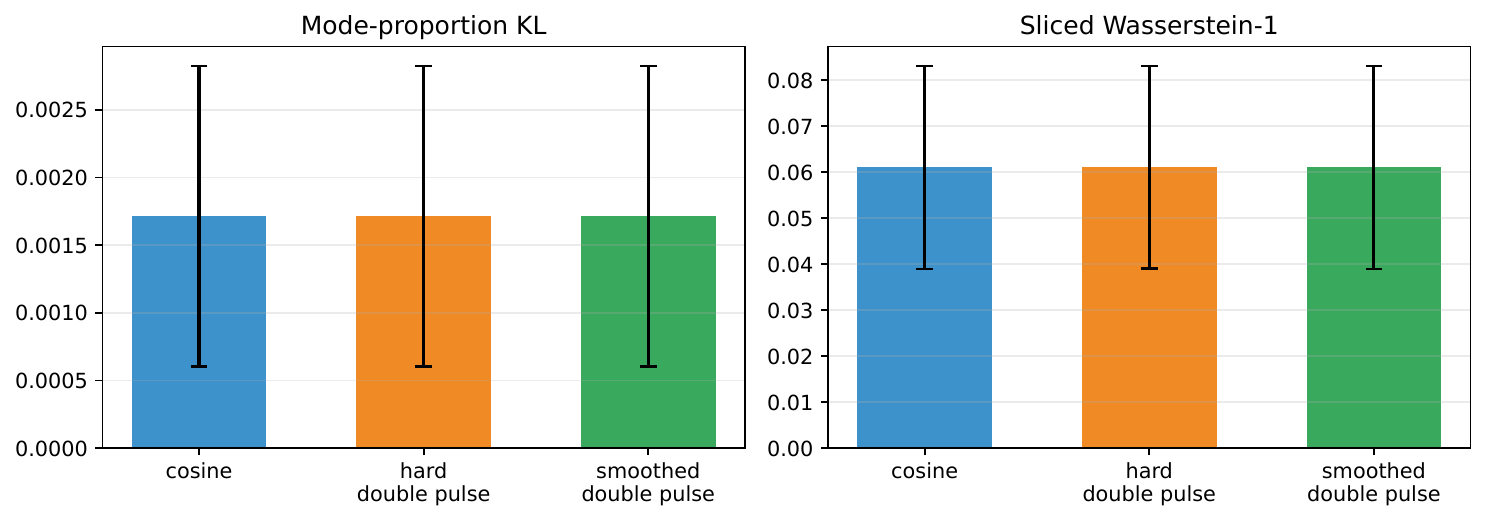}
  \caption{Mode-proportion KL and sliced-$W_1$ over three paired repetitions, with error bars showing one sample standard deviation.  The mode KL is approximately $0.0017$ and sliced-$W_1$ approximately $0.0611$ for all three schedules.}
  \label{fig:ch7-frozen-toy-metrics}
\end{figure}

The three schedules cover all eight modes, with class consistency near $99.7\%$.  Their nearly identical terminal metrics agree with the cumulative-noise-time invariance of this time-independent frozen proxy: the continuous dynamics depend on $h_t=\int_0^t\beta(s)\dd s$, so equal total budgets induce the same terminal law.  The physical-time discretization errors decrease under refinement.  For example, the paired root-mean-square error of the hard double pulse decreases from $0.0275$ at 500 steps to $0.00317$ at 4,000 steps; the corresponding smoothed-pulse errors decrease from $0.0157$ to $0.00183$.  Thus the experiment verifies stable mode recovery and distinguishes discretization effects from genuine schedule dependence.

\FloatBarrier
\subsubsection{CIFAR-10 Class-Conditional CFG Generation}
\label{sec:ch7-cifar}

The preceding experiments mainly evaluate $\overline{k}_0$ or low-dimensional distributional distances.  We also evaluate class-conditional CFG generation on CIFAR-10.  Given a class label $y$, samples are generated from standard Gaussian noise along a 1,000-step DDPM reverse chain using
\[
  \hat\varepsilon=\hat\varepsilon_u+s(\hat\varepsilon_c-\hat\varepsilon_u).
\]
This sampler uses the standard CFG rule; the analytic score-mixing proxy in Table~\ref{tab:tilde-literature} is used only for the surrogate analysis.

We compare matched training/sampling configurations using class-conditional DDPM checkpoints trained with their respective schedules.  The pulse configuration is the smoothed $\sigma=0$ single pulse for constant CFG strength ($\beta_{\max}=4$, $C=1.2$, $\tau=0.3$), and the cosine baseline has the same budget.  We use CFG strength $s=2.0$ and eight samples per class (80 total).  The experiment reports FID and an empirical guidance-residual diagnostic $R_{\mathrm{CFG}}$, estimated from $\|\hat\varepsilon_{\mathrm{cfg}}-\hat\varepsilon_{\mathrm{cond}}\|^2/(1-\bar\alpha_t)$.

Table~\ref{tab:cifar10-cfg-gen} reports a reduction of the residual diagnostic from $4.04\times10^5$ to $559$ and a reduction of FID from $231.34$ to $221.70$, a relative improvement of $4.2\%$.  Both reported metrics favor the smoothed pulse in this pilot experiment.  Because the evaluation contains only 80 generated images, these observations provide preliminary empirical evidence for the method; larger repeated evaluations are needed to establish how consistently the image-quality gain transfers to other settings.

\input{ch7_cifar_gen_table.tex}

\begin{figure}[htbp]
  \centering
  \begin{subfigure}{0.48\textwidth}
    \centering\includegraphics[width=\textwidth]{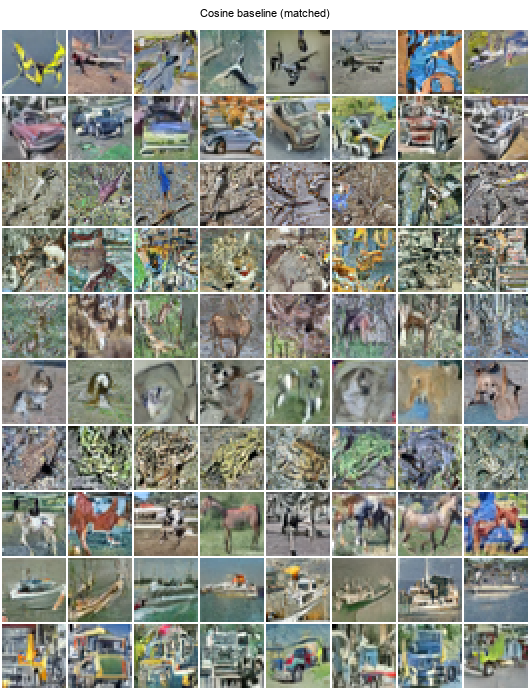}
    \caption{Cosine baseline}
  \end{subfigure}\hfill
  \begin{subfigure}{0.48\textwidth}
    \centering\includegraphics[width=\textwidth]{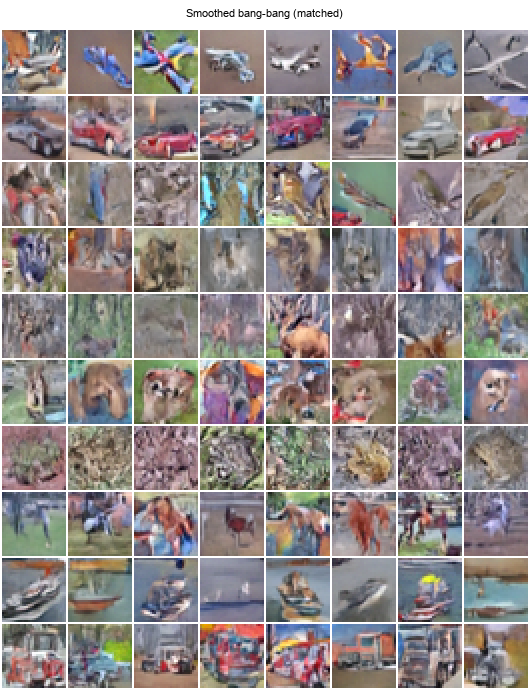}
    \caption{Bang-bang ($\sigma=0$, smoothed single pulse)}
  \end{subfigure}
  \caption{CIFAR-10 class-conditional CFG samples ($s=2.0$, 1,000 DDPM steps).  Each row is a class and each column a random seed.  The bang-bang schedule has a much lower $R_{\mathrm{CFG}}$ diagnostic than cosine, and its FID is slightly lower in this small-sample experiment.}
  \label{fig:cifar10-sample-8x10}
\end{figure}

\mainsection{Conclusion}

This paper studies how error introduced by conditional guidance proxies propagates under noise scheduling in conditional diffusion sampling.  Assuming an exact unconditional score, it formulates the discrepancy between the exact conditional reverse process and the proxy conditional reverse process as a relative-entropy evolution problem.  A log-Sobolev inequality (LSI) and Young's inequality yield a closed evaluation ODE.  Its terminal value $\overline{k}_0$ is a computable upper bound on the true conditional bias $k_0$, and thus a common surrogate objective for comparing noise schedules.

Under a total noise budget and amplitude constraint, normal optimal controls satisfy the PMP endpoint rule; bang-bang structure almost everywhere follows when the switching-function zero set has measure zero.  The linear-Gaussian model then supplies an explicitly computable validation setting: the true likelihood, proxy error source $J_t$, and switching function are all obtained from finite-dimensional moment equations.  SPA and MSA experiments show that, although pulse locations depend on the proxy family and $s(t)$, optimal noise is usually concentrated in a small number of time windows.  This observation motivates the experimental design of Section~4: rather than enumerating arbitrary multi-switch schedules, it compares the two low-dimensional candidate families of single and double pulses.

Numerical experiments for six common proxies show that fixed bang-bang rules generally outperform budget-matched cosine schedules on $\overline{k}_0$, and retain their main advantage after smoothing.  More specifically, the prescribed double-pulse candidates for the first four families and single-pulse candidates for the remaining two improve cosine under the stated default profiles.  These comparisons support the candidates as reproducible baselines, while the optimal pulse count and placement remain profile-dependent.  The eight-mode reverse-SDE experiment shows comparable terminal mode coverage under equal-budget schedules, consistent with cumulative-noise-time invariance of a frozen, time-independent proxy.  The small CIFAR-10 experiment provides preliminary empirical evidence: the smoothed CFG single pulse improves the reported residual diagnostic and FID.

Several questions remain for extending the analysis to practical samplers.  First, beyond the Gaussian setting, estimating $J_t$ requires accounting for its dependence on the proxy path distribution $\tilde q_t$.  Second, the relation between actual classifier-free-guidance trajectories and the KL-type proxy upper bound requires a more rigorous treatment.  Third, derivative constraints of smooth windows, discrete-time error, and budget allocation could be combined into a differentiable optimization problem.  Finally, larger image tasks and real inverse problems are needed to test the scope of smoothed bang-bang schedules under a more reliable multi-metric evaluation protocol.
\appendix
\setcounter{section}{0}
\renewcommand{\thesection}{\Alph{section}}
\renewcommand{\thesubsection}{\thesection.\arabic{subsection}}
\renewcommand{\thesubsubsection}{\thesubsection.\arabic{subsubsection}}
\titleformat{\section}{\normalfont\Large\bfseries}{Appendix~\thesection}{1em}{}
\mainsection{Proofs of the Main Results}
\label{app:proofs}

This appendix proves the likelihood-evolution equation, LSI bounds, relative-entropy identity, terminal-value comparison, and PMP results used in Sections~2 and~3.  It also gives the supporting Gaussian calculations.  All integrations by parts assume the stated regularity and decay conditions.

\subsection{Propagation of the Likelihood Along the Forward Process}
\label{app:likelihood-pde}

Under suitable regularity conditions, $\ell_t(x)=p(y\mid X_t=x)$ satisfies
\begin{equation}
\partial_t\ell_t=\bigl[-f_t+\beta(t)\nabla\log p_t\bigr]\cdot\nabla\ell_t+\frac12\beta(t)\Delta\ell_t,
\qquad \ell_0(x)=p(y\mid X_0=x).
\label{eq:likelihood-pde}
\end{equation}
To see this, put $g_t(x)=p_t(x)\ell_t(x)$, the joint density at the fixed observation $y$.  Both $g_t$ and $p_t$ satisfy the forward Fokker--Planck equation.  Substituting $g_t=p_t\ell_t$ and subtracting $\ell_t\partial_t p_t$ gives~\eqref{eq:likelihood-pde}.  Thus $\ell_t$ evolves with the reverse-drift operator, rather than the forward generator alone.  Equivalently, for $h_t=\log\ell_t$, 
\[
\partial_th_t=\bigl[-f_t+\beta(t)\nabla\log p_t\bigr]\cdot\nabla h_t+\frac12\beta(t)\Delta h_t+\frac12\beta(t)|\nabla h_t|^2.
\]

\subsection{Sufficient Conditions for the LSI}
\label{app:lsi-sufficient}

\begin{prop}[Sufficient LSI conditions used in this paper]
\label{prop:lsi-sufficient}
\begin{enumerate}[leftmargin=2em]
\item \textbf{Gaussian case.} If $q_t=\mathcal N(m_t,\Sigma_t)$ with $\Sigma_t\succ0$, then \eqref{eq:lsi} holds with $\alpha_t=2/\lambda_{\max}(\Sigma_t)$.  This is the case used in the linear-Gaussian calculations.
\item \textbf{Gaussian smoothing of bounded data.} Suppose that, after forward diffusion or explicit smoothing, $q_t=\nu_t*\mathcal N(0,\sigma_t^2I_d)$, $\operatorname{supp}\nu_t\subset B(0,R_t)$, and $\sigma_t>R_t$.  Then \eqref{eq:lsi} holds and one may take
\[
\alpha_t=2\left(\frac1{\sigma_t^2}-\frac{R_t^2}{\sigma_t^4}\right).
\]
This is a sufficient condition on $q_t$ itself; it does not establish an LSI uniformly down to $t=0$, nor does it follow solely from bounded training data when the reference reverse process has a mismatched terminal initialization.  More general compact-support Gaussian-convolution conditions are given in \cite{zimmermann2013lsi,cattiaux2021perturbed}.
\end{enumerate}
\end{prop}

\begin{proof}
For a Gaussian $q_t$, $-\nabla^2\log q_t=\Sigma_t^{-1}$.  Applying the Bakry--\'Emery criterion with $\kappa_t=\lambda_{\min}(\Sigma_t^{-1})$ gives $\alpha_t=2/\lambda_{\max}(\Sigma_t)$.

Let $\gamma_{\sigma_t}$ denote the Gaussian density with covariance $\sigma_t^2I_d$, and write
\[
q_t(x)=\int\gamma_{\sigma_t}(x-y)\nu_t(\dd y)=e^{-V_t(x)}.
\]
Let $\pi_x(\dd y)\propto\gamma_{\sigma_t}(x-y)\nu_t(\dd y)$ be the posterior distribution of $Y$ given $x$.  Differentiation gives
\[
\nabla V_t(x)=\frac{x-\E_{\pi_x}Y}{\sigma_t^2},\qquad
\nabla^2V_t(x)=\frac1{\sigma_t^2}I_d-\frac1{\sigma_t^4}\operatorname{Cov}_{\pi_x}(Y).
\]
For any unit vector $u$, compact support yields
\[
u^\top\operatorname{Cov}_{\pi_x}(Y)u=\operatorname{Var}_{\pi_x}(u^\top Y)\le R_t^2.\]
Hence
\[
\nabla^2V_t(x)\succeq\left(\frac1{\sigma_t^2}-\frac{R_t^2}{\sigma_t^4}\right)I_d.
\]
The right-hand side is positive for $\sigma_t>R_t$, so Bakry--\'Emery proves the claimed LSI bound.
\end{proof}

\subsection{Relative-Entropy Evolution Identity}
\label{app:kl-evolution}

\begin{prop}[Relative entropy without proxy error]
\label{prop:exact-kl}
Suppose $q_t$ and $\tilde q_t$ both satisfy
\[
\partial_tu_t=-\diver(b_tu_t)-\frac12\beta(t)\Delta u_t,
\qquad b_t=f_t-\beta(t)(\nabla\log p_t+\nabla\log\ell_t),
\]
and decay sufficiently rapidly for integration by parts.  With $r_t=\tilde q_t/q_t$,
\begin{equation}
\frac{\dd}{\dd t}\KL(\tilde q_t\|q_t)=\frac12\beta(t)\int_{\mathbb R^d}\tilde q_t|\nabla\log r_t|^2\dd x.
\label{eq:exact-kl-identity}
\end{equation}
In particular, if $q_T=\tilde q_T$, then $q_t=\tilde q_t$ for every $t\in[0,T]$.
\end{prop}

\begin{proof}
Set $k_t=\int\tilde q_t\log r_t\dd x$.  Differentiating and using mass conservation gives
\[
\frac{\dd}{\dd t}k_t=\int(\partial_t\tilde q_t)\log r_t\dd x-\int\tilde q_t\frac{\partial_tq_t}{q_t}\dd x.
\]
Substituting the two Fokker--Planck equations and integrating by parts, the drift terms cancel.  The remaining diffusion terms equal
\[
\frac12\beta(t)\int\tilde q_t(\nabla\log\tilde q_t-\nabla\log q_t)\cdot\nabla\log r_t\dd x,
\]
which is \eqref{eq:exact-kl-identity}.  If the terminal laws agree, $k_T=0$; non-negativity and the identity imply $k_t=0$, hence equality of the densities almost everywhere.
\end{proof}

\begin{proof}[Relative entropy with proxy error]
The proxy drift is $\tilde b_t=b_t-\beta(t)\nabla\log m_t$.  Repeating the preceding calculation introduces exactly one additional term,
\[
\int\tilde q_t(\tilde b_t-b_t)\cdot\nabla\log r_t\dd x
=-\beta(t)\int\tilde q_t\langle\nabla\log m_t,\nabla\log r_t\rangle\dd x.
\]
Thus
\[
\frac{\dd}{\dd t}k_t=\frac12\beta(t)\int\tilde q_t|\nabla\log r_t|^2\dd x-\beta(t)\int\tilde q_t\langle\nabla\log r_t,\nabla\log m_t\rangle\dd x,
\]
as used in the main text.
\end{proof}
\subsubsection{Term-by-Term Relative-Entropy Calculation}
Starting from $k_t=\int\tilde q_t\log(\tilde q_t/q_t)\dd x$, mass conservation gives
\begin{equation}
\frac{\dd}{\dd t}k_t=\int(\partial_t\tilde q_t)\log r_t\dd x-\int\tilde q_t\frac{\partial_tq_t}{q_t}\dd x.
\label{eq:kl-derivative-start}
\end{equation}
For a common drift $b_t$, integration by parts gives
\begin{align}
\int(\partial_t\tilde q_t)\log r_t\dd x&=\int b_t\tilde q_t\cdot\nabla\log r_t\dd x+\tfrac12\beta(t)\int\tilde q_t\nabla\log\tilde q_t\cdot\nabla\log r_t\dd x,\label{eq:term-one}\\
-\int\tilde q_t\frac{\partial_tq_t}{q_t}\dd x&=-\int b_t\tilde q_t\cdot\nabla\log r_t\dd x-\tfrac12\beta(t)\int\tilde q_t\nabla\log q_t\cdot\nabla\log r_t\dd x.\label{eq:term-two}
\end{align}
The drift terms cancel and yield the Fisher-information term.  The proxy-drift difference $-\beta(t)\nabla\log m_t$ supplies the cross term in the main relative-entropy identity.

\subsubsection{Young--LSI Closure in Detail}\label{app:kl-closure}
Fix $0<\varepsilon<1/2$.  With $u=\nabla\log r_t$ and $v=\nabla\log m_t$, Young's inequality gives
\[
-\langle u,v\rangle\ge-\varepsilon|u|^2-\frac{|v|^2}{4\varepsilon}.
\]
Substituting this bound into the relative-entropy evolution identity and using the definitions of $J_t$ and $C_\varepsilon$ in~\eqref{eq:A-J-C} yields
\begin{equation}
k_t'\ge(\tfrac12-\varepsilon)\beta(t)\I(\tilde q_t\|q_t)-C_\varepsilon\beta(t)J_t.\label{eq:young-step}
\end{equation}
The LSI~\eqref{eq:lsi} gives $\I(\tilde q_t\|q_t)\ge\alpha_tk_t$.  Since $\beta(t)\ge0$ and $\tfrac12-\varepsilon>0$, we obtain
\[
k_t'\ge A_t\beta(t)k_t-C_\varepsilon\beta(t)J_t,
\qquad A_t=(\tfrac12-\varepsilon)\alpha_t,
\]
which proves~\eqref{eq:closed-kl-ineq}.  The terminal-value comparison argument is given separately in Appendix~\ref{app:comparison}.

\subsection{Comparison Principle}
\label{app:comparison}
\begin{prop}[Comparison principle]\label{prop:comparison}
If $k_t$ satisfies \eqref{eq:closed-kl-ineq}, $k_T=0$, and $\overline{k}_t$ satisfies \eqref{eq:k-ode}, then $k_t\le\overline{k}_t$ for every $t\in[0,T]$.
\end{prop}
\begin{proof}
Put $\Lambda(t)=\int_0^tA_s\beta(s)\dd s$ and $\mu(t)=e^{-\Lambda(t)}$.  The closed inequality implies $(\mu k)'\ge-\mu C_\varepsilon\beta J$.  Integrating from $t$ to $T$ and using $k_T=0$ gives
\[
k_t\le e^{\Lambda(t)}\int_t^TC_\varepsilon\beta(s)J_se^{-\Lambda(s)}\dd s,
\]
which is precisely the explicit solution \eqref{eq:k-general} of \eqref{eq:k-ode}.
\end{proof}

\subsection{Explicit Evaluation ODE and its Forward-Control Equivalent}\label{app:y-ode}
\begin{lemma}[Explicit formula]\label{lem:kbar0-formula}
The terminal-value ODE~\eqref{eq:k-ode} has the solution~\eqref{eq:k-general}, and its value at zero is~\eqref{eq:k0-formula}.
\end{lemma}
\begin{proof}
Differentiating $e^{-\Lambda(t)}\overline{k}_t$ gives $-e^{-\Lambda(t)}C_\varepsilon\beta(t)J_t$.  Integrating to $T$ proves both formulas.
\end{proof}
\begin{lemma}[Equivalence to the forward problem]\label{lem:equivalent-forward}
For every admissible $\beta(\cdot)$, $\mathcal J[\beta]=\overline{k}_0$.
\end{lemma}
\begin{proof} From \eqref{eq:def-w}, $w_t=e^{-\int_0^tA_s\beta(s)\dd s}$; substitution into \eqref{eq:k0-formula} gives $\overline{k}_0=C_\varepsilon\int_0^TJ_t\beta(t)w_t\dd t=\mathcal J[\beta]$. \end{proof}

\subsection{Proof of Theorem~\ref{thm:pmp-ode}: PMP}\label{app:pmp-bangbang}
\begin{proof}
By Pontryagin's maximum principle \cite{pontryagin1962mathematical,yong1999stochastic}, introduce a multiplier $\lambda$ for $\int_0^T\beta(t)\dd t=C$.  PMP gives the adjoint equation
\[
\dot p_t=-\beta^*(t)(C_\varepsilon J_t-A_tp_t),\qquad p_T=0,
\]
and pointwise minimization of the affine Hamiltonian
\[
\mathcal H(t,w,u,p,\lambda)=u[(C_\varepsilon J_t-A_tp)w+\lambda].
\]
Writing $\Phi_t=(C_\varepsilon J_t-A_tp_t)w_t^*+\lambda$ therefore gives $\beta^*(t)=0$ for $\Phi_t>0$ and $\beta^*(t)=\beta_{\max}$ for $\Phi_t<0$, almost everywhere.  If $\Phi_t\ne0$ almost everywhere, this endpoint rule holds almost everywhere and the optimum is bang-bang.  The required condition is that the zero set of $\Phi$ has measure zero.
\end{proof}
\subsection{Gaussian Calculations}\label{app:gaussian-calculations}
\subsubsection{Scalar Degeneracy}\label{app:scalar-gaussian}

This subsection gives the formulas behind the scalar degeneracy in Section~3.  For $d=1$, $B$, $c$, $\Sigma_t$, and $C_t$ are scalars; write the proxy covariance as $\sigma_t$ and define $h_t=\int_0^t\beta(s)\dd s$.

\begin{prop}[Scalar state equations]\label{prop:scalar-state}
In one dimension,
\[
\chi_t=e^{-h_t/2},\qquad C_t=1-(1-\Sigma_0)e^{-h_t}.
\]
Moreover,
\begin{align}
\mu_t'&=\beta(t)\left[(C_t^{-1}+D_t+s(t)B-\tfrac12)\mu_t-\chi_tC_t^{-1}m_0-d_t-s(t)c\right],\quad\mu_T=0,\\
\sigma_t'&=\beta(t)\left[2(C_t^{-1}+D_t+s(t)B-\tfrac12)\sigma_t-1\right],\quad\sigma_T=1,
\end{align}
and
\begin{equation}J_t=s(t)^2\bigl(B^2\sigma_t+(c-B\mu_t)^2\bigr).\label{eq:scalar-J}\end{equation}
\end{prop}
\begin{proof} These are the scalar forms of \eqref{eq:def-chi}, \eqref{eq:forward-gaussian}, \eqref{eq:M-r-tf}, and \eqref{eq:J-gaussian-tf}. \end{proof}

\begin{prop}[Scalar evaluation coefficient]\label{prop:scalar-At}
If the exact conditional density is $q_t=\mathcal N(\widehat\mu_t,\widehat\sigma_t)$ with $\widehat\sigma_t>0$, then
\[
\alpha_t=\frac2{\widehat\sigma_t},\qquad A_t=\frac{1-2\varepsilon}{\widehat\sigma_t}.
\]
\end{prop}
\begin{proof} Apply Proposition~\ref{prop:lsi-sufficient} to the one-dimensional Gaussian, then use $A_t=(1/2-\varepsilon)\alpha_t$. \end{proof}

\begin{thm}[Explicit scalar value]\label{thm:scalar-explicit}
Suppose $J_t=\bar J(h_t)$ and $A_t=\bar A(h_t)$.  In particular, for Gaussian $q_t$ whose variance depends only on $h_t$, $\bar A(h)=(1-2\varepsilon)/\widehat\sigma(h)$.  Then the surrogate value depends only on $C=\int_0^T\beta(t)\dd t$, is given by \eqref{eq:scalar-explicit-value}, and every feasible schedule with this budget is optimal.
\end{thm}

\subsubsection{Intermediate Results in the High-Dimensional Linear-Gaussian Case}
\begin{prop}[State equations in the high-dimensional Gaussian example]\label{prop:gaussian-state}
For $\chi_t=\exp(-\frac12\int_0^t\beta(s)\dd s)$ and $C_t=\chi_t^2\Sigma_0+(1-\chi_t^2)I_d$,
\begin{align}
\chi_t'&=-\tfrac12\beta(t)\chi_t,\qquad \chi_0=1,\label{eq:chi-ode}\\
C_t'&=\beta(t)(I_d-C_t),\qquad C_0=\Sigma_0.\label{eq:C-ode}
\end{align}
\end{prop}
\begin{proof} Differentiate the definitions directly. \end{proof}

\begin{prop}[Explicit exact conditional likelihood]\label{prop:exact-likelihood-gaussian}
Define $L_t=\chi_t\Sigma_0C_t^{-1}$, $b_t=m_0-\chi_t^2\Sigma_0C_t^{-1}m_0$, $S_t=\Sigma_0-\chi_t^2\Sigma_0C_t^{-1}\Sigma_0$, and $R_t=R+AS_tA^\top$.  Then
\[
\ell_t(x)=\frac{\exp\{-\frac12(y-A(L_tx+b_t))^\top R_t^{-1}(y-A(L_tx+b_t))\}}{(2\pi)^{m/2}(\det R_t)^{1/2}},
\]
and $\nabla\log\ell_t(x)=d_t-D_tx$, where
\[
D_t=L_t^\top A^\top R_t^{-1}AL_t,\qquad d_t=L_t^\top A^\top R_t^{-1}(y-Ab_t).
\]
\end{prop}
\begin{prop}[Gaussian closure of the exact conditional density]\label{prop:exact-q-gaussian}
The density of the exact conditional reverse system remains Gaussian, $q_t=\mathcal N(\nu_t,\Pi_t)$, where the mean and covariance satisfy
\begin{align}
\nu_t'&=\beta(t)\left[(C_t^{-1}+D_t-\tfrac12I_d)\nu_t-\chi_tC_t^{-1}m_0-d_t\right],&\nu_T&=0,\label{eq:nu-ode}\\
\Pi_t'&=\beta(t)\left[(C_t^{-1}+D_t-\tfrac12I_d)\Pi_t+\Pi_t(C_t^{-1}+D_t-\tfrac12I_d)^\top-I_d\right],&\Pi_T&=I_d.\label{eq:Pi-ode}
\end{align}
\end{prop}
\begin{proof}
By \eqref{eq:forward-score} and the exact-likelihood gradient, the exact reverse drift is linear:
\[
b_t^{\mathrm{ex}}(x)=\beta(t)(C_t^{-1}+D_t-\tfrac12I_d)x-\beta(t)(\chi_tC_t^{-1}m_0+d_t).
\]
The terminal law is Gaussian and the reverse Fokker--Planck equation preserves the Gaussian family.  Substitution of a Gaussian ansatz and matching first and second moments gives \eqref{eq:nu-ode}--\eqref{eq:Pi-ode}.
\end{proof}

\begin{proof}[Proof of Proposition~\ref{prop:forward-gaussian}]
Variation of constants gives $\dd(\chi_t^{-1}X_t)=\chi_t^{-1}\sqrt{\beta(t)}\dd W_t$, hence
\[
X_t=\chi_tX_0+\chi_t\int_0^t\chi_s^{-1}\sqrt{\beta(s)}\dd W_s.
\]
It follows that $X_t$ is Gaussian with mean $\chi_tm_0$ and covariance $\chi_t^2\Sigma_0+(1-\chi_t^2)I_d$, proving the proposition.
\end{proof}
\begin{proof}[Proof of Proposition~\ref{prop:moment-ode}]
For the reverse Fokker--Planck equation with $b_t(x)=M_tx+r_t$, integration by parts with test functions $x$ and $xx^\top$ gives $\mu_t'=M_t\mu_t+r_t$ and
\[
\frac{\dd}{\dd t}\E[XX^\top]=M_t\E[XX^\top]+\E[XX^\top]M_t^\top-\beta(t)I_d+r_t\mu_t^\top+\mu_tr_t^\top.
\]
Subtracting the derivative of $\mu_t\mu_t^\top$ gives \eqref{eq:sigma-ode}.
\end{proof}
\begin{proof}[Proof of Proposition~\ref{prop:exact-likelihood-gaussian}]
Joint Gaussianity gives $X_0\mid X_t=x\sim\mathcal N(L_tx+b_t,S_t)$.  Combining this law with $y\mid X_0\sim\mathcal N(AX_0,R)$ yields $y\mid X_t=x\sim\mathcal N(A(L_tx+b_t),R_t)$.  This proves the likelihood formula; differentiation of its exponent gives its score.
\end{proof}
\begin{proof}[Proof of Theorem~\ref{thm:scalar-explicit}]
All scalar states depend only on $h_t$, so substitute $J_t=\bar J(h_t)$ and $A_t=\bar A(h_t)$ into the objective and change variables from $t$ to $h=h_t$.  The result is \eqref{eq:scalar-explicit-value}, which contains no temporal placement of the control.\end{proof}

\subsection{Supplementary Numerical Tables for Section~4}\label{app:ch7-extra-tables}
Tables~\ref{tab:ch7-vs-cosine} and~\ref{tab:ch7-profile-reconciled} summarize the 744 VP-surrogate instance--profile combinations and the individual guidance profiles.  Tables~\ref{tab:gaussian-recomputed-defaults}--\ref{tab:gaussian-baseline-comparison} report a separate comparison using the full ten-dimensional Gaussian moment system, with the parameters of Figure~\ref{fig:ch6-spa-d3} and the 24 profiles in Section~4.  All controls have budget $1.2$ and amplitude at most 4.  The cosine control is proportional to $0.2+0.9(1-\cos(\pi t/T))$.  Single- and double-pulse objectives are optimized within their respective families; MSA is initialized from pulse and random schedules.  Independent ODE integration and directional finite differences check the objective values and gradients.

\input{ch7_stats_table.tex}
\input{ch7_profile_detail_table.tex}
For the smooth candidates, let $W(t)$ be the hard-window indicators convolved with a normalized raised-cosine kernel of radius $0.08T$.  With $\beta_{\mathrm{floor}}=0.0025\beta_{\max}$, set
\[
\beta_{\mathrm{smooth}}(t)=\beta_{\mathrm{floor}}+(\beta_{\max}-\beta_{\mathrm{floor}})(1-e^{-\lambda W(t)}),
\]
where $\lambda>0$ enforces the noise budget.  The resulting schedules are positive and satisfy the amplitude bound.

\input{ch6_gaussian_default_comparison.tex}
\clearpage
\input{ch6_gaussian_all_comparison.tex}
\input{ch6_gaussian_baseline_summary.tex}

\end{document}

%% file: ch7_smooth_stats_table.tex
\begin{table}[H]
\centering
\caption{VP-surrogate benchmark evaluations on the same 31 datasets, using the default guidance profile specified in the main text for each family.  Positive improvement favors the candidate over its paired cosine baseline.}
\label{tab:ch7-smooth-vs-cosine}
\footnotesize\setlength{\tabcolsep}{4pt}\renewcommand{\arraystretch}{1.3}
\resizebox{\textwidth}{!}{%
\begin{tabular}{p{4.1cm} l l c c r}
\toprule
Proxy & Guidance profile & Candidate & Cases & Wins & Median improvement (\%)\\
\midrule
Frozen initial-time likelihood & Frozen & Double & 31 & 30/31 & 0.98\\
Time-varying powered frozen likelihood & Linear increasing & Double & 31 & 31/31 & 44.37\\
Scaled conditional likelihood & Cosine increasing & Double & 31 & 31/31 & 94.78\\
Classifier guidance with leakage & Cosine increasing & Double & 31 & 31/31 & 83.96\\
CFG score-mixing proxy & Cosine increasing & Single & 31 & 31/31 & 96.02\\
Training-free gradient guidance & UG-type decay & Single & 31 & 31/31 & 30.92\\
\bottomrule
\end{tabular}}
\end{table}

%% file: ch7_common_baselines_table.tex
\begin{table}[H]
  \centering
  \caption{Common noise-scheduling baselines used in this paper}
  \label{tab:ch7-common-baselines}
  \footnotesize
  \setlength{\tabcolsep}{5pt}
  \renewcommand{\arraystretch}{1.25}
  \begin{tabularx}{\textwidth}{>{\raggedright\arraybackslash}p{2.8cm} >{\raggedright\arraybackslash}X >{\raggedright\arraybackslash}p{3.4cm}}
    \toprule
    Schedule & Form & Purpose \\
    \midrule
    constant & $\beta(t)\equiv C/T$ & Checks uniform budget allocation \\
    linear increasing & $\beta(t)\propto 0.2+1.8t/T$ & Models progressively stronger late-time noise \\
    linear decreasing & $\beta(t)\propto 0.2+1.8(1-t/T)$ & Models stronger early-time and weaker late-time noise \\
    cosine & $\beta(t)\propto 0.2+0.9(1-\cos(\pi t/T))$ & Common smooth baseline \\
    hard pulse & Full-amplitude single or double pulse & Corresponds to the PMP structural extremum \\
    smooth pulse & Smooth-window single or double pulse & Final engineering recommendation \\
    \bottomrule
  \end{tabularx}
\end{table}

%% file: ch7_frozen_toy_table.tex
\begin{table}[H]
  \centering
  \caption{Eight-mode frozen-likelihood reverse-SDE experiment: 4,000 stochastic-Heun steps, 2,000 samples per schedule and three paired repetitions. All schedules have budget $C=5.7$ and amplitude at most 20. Entries are mean $\pm$ sample standard deviation; no score model is trained.}
  \label{tab:ch7-frozen-toy}
  \footnotesize
  \setlength{\tabcolsep}{5pt}
  \renewcommand{\arraystretch}{1.3}
  \resizebox{\textwidth}{!}{%
  \begin{tabular}{l c c c c}
    \toprule
    Schedule & Mode KL $\downarrow$ & Sliced-$W_1$ $\downarrow$ & Covered modes $\uparrow$ & Class consistency (\%) $\uparrow$ \\
    \midrule
Cosine baseline & $0.00172\pm0.00111$ & $0.06109\pm0.02205$ & $8.0\pm0.0$ & $99.75\pm0.05$ \\
Hard middle double pulse & $0.00172\pm0.00111$ & $0.06111\pm0.02206$ & $8.0\pm0.0$ & $99.73\pm0.08$ \\
Smoothed middle double pulse & $0.00172\pm0.00111$ & $0.06107\pm0.02203$ & $8.0\pm0.0$ & $99.75\pm0.05$ \\
    \bottomrule
  \end{tabular}}
\end{table}

%% file: ch7_cifar_gen_table.tex
\begin{table}[H]
  \centering
  \caption{CIFAR-10 class-conditional CFG generation: cosine versus the smoothed single-pulse schedule ($\sigma=0$; CFG $s=2.0$, 1,000 DDPM steps, 8 images per class, 80 images total; $^\ast$ marks the best entry).}
  \label{tab:cifar10-cfg-gen}
  \footnotesize
  \setlength{\tabcolsep}{4pt}
  \renewcommand{\arraystretch}{1.25}
  \resizebox{\textwidth}{!}{%
  \begin{tabular}{c l c c c c}
    \toprule
    CFG strength $s$ & Training/sampling schedule & FID $\downarrow$ & Total $R_{\mathrm{CFG}}$ $\downarrow$ & FID versus cosine & $R_{\mathrm{CFG}}$ versus cosine \\
    \midrule
    2.0 & Cosine baseline & 231.34 & $4.04\times10^{5}$ & --- & --- \\
    2.0 & CFG bang-bang single pulse ($\sigma=0$) & 221.70$^\ast$ & $5.59\times10^{2}$$^\ast$ & $+4.2\%$ & $+99.9\%$ \\
    \bottomrule
  \end{tabular}}
\end{table}

%% file: ch7_stats_table.tex
\begin{table}[H]
\centering
\caption{VP-surrogate results on 31 benchmark instances across 24 guidance profiles; counts refer to instance--profile combinations. The recommendation uses double-pulse candidates for the first four families and single-pulse candidates for the remaining two. }
\label{tab:ch7-vs-cosine}
\footnotesize\setlength{\tabcolsep}{4pt}\renewcommand{\arraystretch}{1.3}
\resizebox{\textwidth}{!}{%
\begin{tabular}{p{4.5cm} c c c r r}
\toprule
Proxy & Profiles & Cases & Wins & Median improvement (\%) & Mean improvement (\%)\\
\midrule
Frozen initial-time likelihood & 1 & 31 & 30/31 & 0.98 & 2.36\\
Time-varying powered frozen likelihood & 4 & 124 & 120/124 & 13.63 & 23.86\\
Scaled conditional likelihood & 5 & 155 & 93/155 & 11.64 & 32.47\\
Classifier guidance with leakage & 5 & 155 & 95/155 & 2.27 & 26.34\\
CFG score-mixing proxy & 5 & 155 & 155/155 & 89.83 & 59.61\\
Training-free gradient guidance & 4 & 124 & 124/124 & 42.71 & 46.15\\
\bottomrule
\end{tabular}}
\end{table}

%% file: ch7_profile_detail_table.tex
\footnotesize
\begin{longtable}{p{3.25cm} p{2.6cm} c c r r}
\caption{VP-surrogate results by guidance profile. Both prescribed pulse candidates are reported on all 31 datasets; positive percentages favor the candidate over cosine.}\label{tab:ch7-profile-reconciled}\\
\toprule Proxy & Profile & $N$ & Wins & Single median (\%) & Double median (\%)\\\midrule\endfirsthead
\toprule Proxy & Profile & $N$ & Wins & Single median (\%) & Double median (\%)\\\midrule\endhead
Frozen initial-time likelihood & Frozen & 31 & 30/31 & 4.64 & 0.98\\
Scaled conditional likelihood & Constant 2 & 31 & 8/31 & 3.49 & -0.28\\
Scaled conditional likelihood & Constant 4 & 31 & 5/31 & 3.31 & -0.29\\
Scaled conditional likelihood & Linear increasing & 31 & 31/31 & 93.84 & 89.88\\
Scaled conditional likelihood & Cosine increasing & 31 & 31/31 & 98.59 & 94.78\\
Scaled conditional likelihood & Late interval & 31 & 18/31 & 6.80 & 10.83\\
Classifier guidance with leakage & Constant 2 & 31 & 11/31 & 3.70 & -0.16\\
Classifier guidance with leakage & Constant 4 & 31 & 7/31 & 3.58 & -0.20\\
Classifier guidance with leakage & Linear increasing & 31 & 31/31 & 81.87 & 76.61\\
Classifier guidance with leakage & Cosine increasing & 31 & 31/31 & 88.28 & 83.96\\
Classifier guidance with leakage & Late interval & 31 & 15/31 & 33.55 & -1.83\\
Time-varying powered frozen likelihood & Constant 1 & 31 & 30/31 & 4.64 & 0.98\\
Time-varying powered frozen likelihood & Constant 1.5 & 31 & 28/31 & 4.59 & 0.87\\
Time-varying powered frozen likelihood & Linear increasing & 31 & 31/31 & 46.99 & 44.37\\
Time-varying powered frozen likelihood & Cosine increasing & 31 & 31/31 & 51.49 & 49.56\\
CFG score-mixing proxy & Constant 7.5 & 31 & 31/31 & 4.70 & 1.24\\
CFG score-mixing proxy & Constant 2 & 31 & 31/31 & 5.06 & 1.53\\
CFG score-mixing proxy & Linear increasing & 31 & 31/31 & 90.04 & 85.09\\
CFG score-mixing proxy & Cosine increasing & 31 & 31/31 & 96.02 & 91.65\\
CFG score-mixing proxy & Late interval & 31 & 31/31 & 100.00 & -5.16\\
Training-free gradient guidance & Constant 4 & 31 & 31/31 & 3.40 & 0.06\\
Training-free gradient guidance & UG-type decay & 31 & 31/31 & 30.92 & 14.48\\
Training-free gradient guidance & Semantic window & 31 & 31/31 & 89.57 & -68.16\\
Training-free gradient guidance & Linear decay & 31 & 31/31 & 63.31 & 34.20\\
\bottomrule
\end{longtable}
\normalsize

%% file: ch6_gaussian_default_comparison.tex
\begin{table}[htbp]
\centering
\caption{Full ten-dimensional Gaussian system under the default profiles: prescribed pulse candidates versus the common cosine baseline. Constant-profile frozen guidance is placement-invariant; its numerical differences are reported as a tie. The smooth candidates use a positive floor and bounded-amplitude raised-cosine windows with exact budget normalization.}
\label{tab:gaussian-recomputed-defaults}
\footnotesize\setlength{\tabcolsep}{5pt}\renewcommand{\arraystretch}{1.3}
\resizebox{\textwidth}{!}{%
\begin{tabular}{p{4.8cm} c r r}
\toprule Proxy & Candidate & Hard improvement (\%) & Smooth improvement (\%)\\\midrule
Frozen initial-time likelihood & Double & Tie & Tie\\
Time-varying powered frozen likelihood & Double & 36.65 & 35.31\\
Scaled conditional likelihood & Double & 96.75 & 96.20\\
Classifier guidance with leakage & Double & 81.13 & 79.57\\
CFG score-mixing proxy & Single & 99.98 & 99.98\\
Training-free gradient guidance & Single & 35.84 & 31.62\\\bottomrule\end{tabular}}\end{table}

%% file: ch6_gaussian_all_comparison.tex
\footnotesize
\begin{longtable}{p{2.6cm} p{2.9cm} r r r r}
\caption{Full Gaussian moment-system comparison for 24 guidance profiles. Single/double columns are optimized within the respective pulse families; the separated two-pulse search uses gap at least $0.12T$ and each width at least $0.03T$. ``Best'' denotes the lowest objective among the feasible MSA candidates tested. All controls have budget $1.2$ and amplitude at most 4.}\label{tab:gaussian-all-recomputed}\\
\toprule Proxy & Profile & Single $\bar k_0$ & Double $\bar k_0$ & Best $\bar k_0$ & Cosine $\bar k_0$\\\midrule\endfirsthead
\toprule Proxy & Profile & Single $\bar k_0$ & Double $\bar k_0$ & Best $\bar k_0$ & Cosine $\bar k_0$\\\midrule\endhead
Frozen & Frozen & 3.02613 & 3.02613 & 3.02613 & 3.02613\\
Powered frozen & Constant 1 & 3.02613 & 3.02613 & 3.02613 & 3.02613\\
Powered frozen & Constant 1.5 & 6.57257 & 6.57257 & 6.57257 & 6.57257\\
Powered frozen & Linear increasing & 3.78540 & 3.87538 & 3.78540 & 6.49691\\
Powered frozen & Cosine increasing & 3.39776 & 3.51936 & 3.39775 & 6.72169\\
Scaled & Constant 2 & 1.18210 & 1.18210 & 1.18210 & 1.18210\\
Scaled & Constant 4 & 6.76871 & 6.76871 & 6.76871 & 6.76871\\
Scaled & Linear increasing & 0.06689 & 0.07286 & 0.06689 & 1.60138\\
Scaled & Cosine increasing & 0.01195 & 0.01861 & 0.01195 & 1.57754\\
Scaled & Late interval & 2.06504 & 2.06613 & 2.06503 & 4.19003\\
Classifier + leakage & Constant 2 & 4.01459 & 4.01459 & 4.01459 & 4.01459\\
Classifier + leakage & Constant 4 & 13.88711 & 13.88711 & 13.88711 & 13.88711\\
Classifier + leakage & Linear increasing & 1.34192 & 1.42689 & 1.34192 & 6.48974\\
Classifier + leakage & Cosine increasing & 0.81872 & 0.92863 & 0.81872 & 6.66926\\
Classifier + leakage & Late interval & 2.06582 & 2.95319 & 2.06582 & 10.29005\\
CFG proxy & Constant 7.5 & $3.163\times10^{6}$ & $3.163\times10^{6}$ & $3.163\times10^{6}$ & $3.163\times10^{6}$\\
CFG proxy & Constant 2 & 100.22769 & 100.22769 & 100.22769 & 100.22770\\
CFG proxy & Linear increasing & 131.97494 & 157.98383 & 131.97493 & $1.223\times10^{5}$\\
CFG proxy & Cosine increasing & 39.53835 & 53.68677 & 39.53835 & $2.490\times10^{5}$\\
CFG proxy & Late interval & 0 & 90.78183 & 0 & $2.572\times10^{6}$\\
Training-free & Constant 4 & 31.24317 & 31.24317 & 31.24317 & 31.24315\\
Training-free & UG-type decay & 28.66192 & 30.44331 & 28.66190 & 44.67466\\
Training-free & Semantic window & 14.46038 & 0 & 0 & 31.84203\\
Training-free & Linear decay & 7.97609 & 9.70720 & 7.97609 & 23.30326\\\bottomrule\end{longtable}\normalsize

%% file: ch6_gaussian_baseline_summary.tex
\begin{table}[htbp]
\centering
\caption{Best tested Gaussian MSA candidates versus five budget-matched baselines across all 24 configurations. Ten constant-profile cases are placement-invariant. Differences within $0.01\%$ are counted as ties; the median column uses the 14 time-varying profiles only. }
\label{tab:gaussian-baseline-comparison}
\footnotesize\renewcommand{\arraystretch}{1.3}
\begin{tabular}{l c c c r}
\toprule Baseline & Wins & Ties & Losses & Median gain (\%)\\\midrule
Constant & 14 & 10 & 0 & 78.31\\
Linear increasing & 14 & 10 & 0 & 82.31\\
Linear decreasing & 14 & 10 & 0 & 75.39\\
Cosine & 14 & 10 & 0 & 83.82\\
Reverse cosine & 14 & 10 & 0 & 71.83\\\bottomrule\end{tabular}\end{table}